\documentclass[11pt]{amsart}
\usepackage[letterpaper,margin=1in]{geometry}
\usepackage[T1]{fontenc}
\usepackage{lmodern,amssymb,mathtools,booktabs,microtype,needspace}
\usepackage{xcolor}
\usepackage{tikz}
\usepackage[colorlinks,allcolors=blue!50!black]{hyperref}
\usepackage[capitalize,nameinlink]{cleveref}

\newtheorem{theorem}{Theorem}[section]
\newtheorem{lemma}[theorem]{Lemma}
\newtheorem{proposition}[theorem]{Proposition}
\newtheorem{corollary}[theorem]{Corollary}
\theoremstyle{definition}
\newtheorem{definition}[theorem]{Definition}
\theoremstyle{remark}
\newtheorem{remark}[theorem]{Remark}
\newtheorem{example}[theorem]{Example}
\numberwithin{equation}{section}

\newcommand{\repo}{\url{https://github.com/jaeohwoo/turan-poisson-insertion}}
\newcommand{\PP}{\mathbb P}
\newcommand{\E}{\mathbb E}
\newcommand{\X}{\mathcal X}
\newcommand{\hist}{\mathcal B}
\newcommand{\dd}{\mathrm d}

\newcommand{\1}{\mathbf 1}
\newcommand{\Pdel}{P_{\mathrm{del}}}
\newcommand{\Vres}{V_{\mathrm{res}}}
\newcommand{\Var}{\operatorname{Var}}
\newcommand{\Cov}{\operatorname{Cov}}
\newcommand{\arx}[1]{\href{https://arxiv.org/abs/#1}{arXiv:#1}}
\newcommand{\doi}[1]{\href{https://doi.org/#1}{doi:#1}}
\allowdisplaybreaks

\begin{document}

\title{Improving de Caen's bound for Tur\'an systems via Poisson insertion}

\author{Jae Oh Woo}
\thanks{Email: \href{mailto:jaeoh.woo@aya.yale.edu}{\texttt{jaeoh.woo@aya.yale.edu}}. This work was done outside the author's role at Amazon Web Services and does not relate to the author's position at Amazon. The views expressed are the author's own and do not represent those of Amazon Web Services or Amazon.}

\subjclass[2020]{Primary 05C65, 05D05; Secondary 05C69, 60G55}
\keywords{Tur\'an systems, hypergraph independence number, de Caen bound, Poisson point process, Palm distribution, hard-core model}

\begin{abstract}
In 1983 de Caen established a general lower bound for Tur\'an systems. We improve its leading constant for every fixed uniformity $r\ge3$. Let $T(n,a+1,r)$ denote the minimum number of edges in an $r$-uniform hypergraph on $n$ vertices with independence number at most $a$, and write $T(n,a+1,r)=(t_*(r)+o(1))\,n^ra^{1-r}$ as $a\to\infty$ and $n/a\to\infty$. De Caen's bound gives $t_*(r)\ge1/r$. We prove
\[
 t_*(r)\ \ge\ \frac1{r(1-\varepsilon_r)},\qquad \varepsilon_r=\frac{(4r)^{-6(r-1)}}{8\,(r-1)!},
\]
and for triples the stronger bound $t_*(3)\ge40/111>0.36036$. Our approach studies a Poisson sample conditioned to contain no forbidden edge. An exact differential identity decomposes the decrease of a normalized insertion failure probability into two nonnegative contributions, a repair deficit and the residual variance after linear regression on the sample size. By examining a typical forbidden edge, we show that either large codegrees suppress insertion or disjoint obstructions force a positive repair deficit. This yields the general improvement without any assumption on the codegrees of the original hypergraph. For triples, a second-order insertion identity further exploits the variance term, and the matching estimate is applied to a random thinning of the link of the root whose retention probabilities depend on the three pair codegrees. We also determine the limiting mean insertion probability in the dilute-codegree regime, with a linear rate in the capped codegree moment that is uniform up to the critical activity and cannot be improved. The general finite bound and the weaker constant $12500/35907$ for triples, including its rational certificate, are formally verified in Lean~4.
\end{abstract}

\maketitle

\section{Introduction}\label{sec:intro}

\subsection{The problem}
For integers $n\ge a+1\ge r\ge2$, a \emph{Tur\'an $(n,a+1,r)$-system} is an $r$-uniform hypergraph on $n$ vertices in which every set of $a+1$ vertices spans at least one edge, that is, whose independence number is at most $a$. Let $T(n,a+1,r)$ be the minimum number of edges of such a system. For $a=r-1$ every $r$-set must be an edge, so $T(n,r,r)=\binom nr$. Averaging over subsets shows that $T(n,a+1,r)/\binom nr$ is nondecreasing in $n$, so the limit
\[
 t(a+1,r)=\lim_{n\to\infty}T(n,a+1,r)\Big/\binom nr
\]
exists. The determination of these numbers is the hypergraph form of Tur\'an's problem~\cite{turan}; it is open for every $r\ge3$, and we refer to the survey of Sidorenko~\cite{sid95} for its history. As recorded by Sidorenko~\cite{sid21}, for each $r\ge2$ there is a constant $t_*(r)$ with
\begin{equation}\label{eq:tstar}
 T(n,a+1,r)=\big(t_*(r)+o(1)\big)\,\frac{n^r}{a^{r-1}}
 \qquad\text{as } a/r\to\infty,\ n/a\to\infty .
\end{equation}
One has $t_*(2)=1/2$ by Tur\'an's theorem, and the conjectured value of the rescaled Tur\'an density for triples is $t_*(3)=2/3$~\cite{sid21}. On the side of constructions, Sidorenko~\cite{sid21} proved $t_*(4)<0.706335$, and for the regime where $r\to\infty$ with $a+1-r$ bounded, Pikhurko~\cite{pikhurko} found constructions that are tight up to a multiplicative constant; Liu and Pikhurko~\cite{lp} treated the intermediate range of $a+1-r$, and Gao, Kuang, Pikhurko and Wang~\cite{gkpw} recently improved the upper bound for Tur\'an $(r+1,r)$-systems for every $r$.

The classical lower bound is due to de Caen~\cite{decaen}:
\begin{equation}\label{eq:decaen}
 t(a+1,r)\ \ge\ \binom a{r-1}^{-1}.
\end{equation}
Since $\binom{a}{r-1}\le a^{r-1}/(r-1)!$, \eqref{eq:decaen} gives $T(n,a+1,r)\ge(1+o(1))\,n^r/(r\,a^{r-1})$, that is, $t_*(r)\ge1/r$. Liu and Pikhurko~\cite[p.~2]{lp} record \eqref{eq:decaen} as the best known general lower bound. In the special case $a=r$, which concerns the complete $r$-graph on $r+1$ vertices, small improvements are known: by Chung and Lu~\cite{cl} for $r=3$ and by Lu and Zhao~\cite{lz} for general $r$. For general $a$, de Caen's leading constant had not been improved. This paper improves its leading constant for every fixed uniformity $r\ge3$ as $a\to\infty$.

\subsection{Main results}
Write $\ell=r-1$ throughout.

\begin{theorem}\label{thm:main}
For every integer $r\ge3$ put
\[
 \varepsilon_r=\frac{(4r)^{-6(r-1)}}{8\,(r-1)!}.
\]
Then
\begin{equation}\label{eq:main}
 t(a+1,r)\ \ge\ \frac{(r-1)!}{(1-\varepsilon_r)\,a^{r-1}}
 \qquad\text{for every } a\ge r-1 .
\end{equation}
Consequently $t_*(r)\ge 1/\big(r(1-\varepsilon_r)\big)$. For triples \eqref{eq:main} holds with $\varepsilon_3=3/40$, which gives
\[
 t_*(3)\ \ge\ \frac{40}{111}\ >\ 0.36036 .
\]
\end{theorem}

Thus the relative gain over the leading term of \eqref{eq:decaen} is $\exp(-O(r\log r))$ in general. For triples, \eqref{eq:main} reads $t(a+1,3)\ge(80/37)\,a^{-2}$, compared with $2/(a(a-1))$ from \eqref{eq:decaen}. Comparing \eqref{eq:main} with \eqref{eq:decaen}, the new bound is stronger at a given $a$ exactly when
\[
 \prod_{i=0}^{r-2}\Big(1-\frac ia\Big)\ >\ 1-\varepsilon_r .
\]
For triples this holds for all $a\ge14$. For the tetrahedron problem $a=3$, $r=3$ the bound gives nothing new. The same argument also yields bounds for every finite $n$ (Corollaries~\ref{cor:finite} and~\ref{cor:finite-rate}); for triples, every hypergraph with $n$ vertices and independence number $a$ has at least $\frac{40}{111}\frac{n^3}{a^2}(1-O(\sqrt{a/n}))$ edges.

The proof of \cref{thm:main} for general $r$, in \cref{sec:patterns,sec:flow,sec:general}, is self-contained and needs no computation. \Cref{sec:triples,sec:dual,sec:completion} sharpen only the constant for triples, to $\varepsilon_3=0.04248$, and the final step there is a certified rational computation (Appendix~\ref{app:verify}). \Cref{sec:sharper} refines the same estimates to $\varepsilon_3=3/40$, with a certified interval computation in integer arithmetic. The finite forms of \cref{thm:main}, for every $r$ and with the constant $\varepsilon_3=0.04248$ for triples, and \cref{thm:conditional} and Corollary~\ref{cor:dilute} have also been verified in the proof assistant Lean~4 (Appendix~\ref{app:lean}). The programs and the Lean formalization are available at \repo. \Cref{sec:sharper} is not formalized. \Cref{sec:conditional} studies the insertion law under additional hypotheses and does not depend on these computations.

The method also produces sufficient conditions for the value $0.4$ for triples. For a pattern of the kind introduced in \cref{sec:patterns}, let $k(a,b)$ be the normalized codegree of a pair and $\Lambda$ its mean under the law of a typical edge (see \cref{sec:conditional}).

\begin{theorem}\label{thm:conditional-intro}
For a regular triple pattern, the normalized objective $A^2p/6$ exceeds $0.4$ if $\Lambda_2=\E^*\min\{k(a,b),2\}\le10^{-4}$, or if $\E^*\exp(-\tfrac12e^{-1/8}k(a,b))\le0.694$. Moreover, along any sequence of regular triple patterns with $\Lambda_2\to0$ the insertion probability at scaled activity $t$ converges, uniformly on $0<t\le\sqrt e$ and at the rate $O(\Lambda_2)$, which cannot be improved, to the unique solution $w_t\in(0,1)$ of $w_t=\exp(-t^2w_t^2/2)$.
\end{theorem}

This is \cref{thm:conditional}, Corollary~\ref{cor:dilute}, \cref{thm:capped} and \cref{thm:critical}, which includes the critical activity $t=\sqrt e$; the condition on $\Lambda_2$ is weaker than the condition $\Lambda\le10^{-4}$ of \cref{thm:conditional}, and an example shows that it is strictly weaker. As $\Lambda_2\to0$ the theorem of Duke, Lefmann and R\"odl gives the stronger statement $A^2p\to\infty$ (Remark~\ref{rem:dlr}); the new content is the explicit threshold and the limiting insertion law, which agrees with the Belief Propagation fixed point of Jenssen, Perkins, Potukuchi and Simkin~\cite{jpps-bp} under a hypothesis of a different kind (\cref{sec:conditional}). These conditions do not cover all patterns, and \cref{thm:main} does not reach $0.4$ for triples; \cref{sec:limits} explains which part of the argument limits the constant.

\subsection{Method}
The proof has three ingredients.

\emph{Patterns.} Lemma~\ref{lem:reduction} replaces a Tur\'an system by a \emph{pattern}: a symmetric $0/1$ function $W$ on $r$-tuples of labels from a finite alphabet, together with a probability vector $x$ on the alphabet. The objective becomes $A^{\ell}p$, where $p$ is the probability that $r$ independent labels form a forbidden edge and $A$ is the largest number of positions, with repetitions allowed, that carry no forbidden edge. Minimizing over $x$ we may assume every label lies in the same mass $p$ of edges. The marginal of a typical edge on each coordinate then equals $x$.

\emph{A differential identity.} Take independent Poisson counts of intensity $zx$ and condition on containing no forbidden edge. This is a hard-core Gibbs measure on lists. Let $w$ be the probability that a fresh label can be inserted. The normalized failure probability $R(t)=\ell!\,(1-w)/(tw)^{\ell}$, with $t=zp^{1/\ell}$, decreases from $1$ at $t=0$ to $\ell!/(A^\ell p)$ at $t=\infty$. Lemma~\ref{lem:flow} shows
\[
 -tR'(t)=\frac{\ell!\,(w-u)}{t^\ell w^{\ell+1}}\big(\Delta+z\Vres\big),
\]
where $\Delta$ is the deficit of single-point repairs of a failed insertion and $\Vres$ is the variance of $U$ unexplained by linear regression on the size. When a fresh point sees two disjoint obstructions no single deletion repairs it, so $\Delta$ is at least $\ell$ times the probability $D(t)$ of this event. Thus a positive lower bound on $D(t)$, uniform over regular patterns on a common interval of $t$, would improve the leading constant in de Caen's bound.

\emph{Typical edges.} The third ingredient decides where the loss comes from by looking at a typical forbidden edge, sampled from the edge Palm law. If a subset of a typical edge has large codegree, insertion of that subset fails often, which already moves $R$ away from $1$ (Lemma~\ref{lem:heavy}). The threshold for a subset of size $j$ decreases with $j$: there are many subsets of intermediate size, but a heavy subset of size $j$ needs only $r-j$ further points to be completed, and the resulting saving in the power of $t$ pays for the smaller threshold. If all such codegrees are small, two light edges through a common root are, with positive probability, the only obstructions around, and $D(t)$ is positive (Lemma~\ref{lem:light}). The argument uses only the regularity of the optimal law and no assumption on the degrees of the original hypergraph.

For triples we sharpen both parts. The void probabilities of the Gibbs list are controlled by Harris's inequality (\cref{sec:triples}). Two disjoint link edges are counted without multiplicity by stopping at the first matching of a uniformly marked prefix. We then use the residual term: a second-order insertion identity (Lemma~\ref{lem:adjoint}) produces a statistic $S$ orthogonal to every affine function of the size, and testing $U$ against $S$ converts single-edge links, which carry no repair deficit, into a positive contribution (Corollary~\ref{cor:trade}). The resulting one-dimensional inequality is certified by an exact rational computation over intervals. Finally, the matching estimate is applied to a random thinning of the link of the root whose retention probability absorbs the known codegree costs of each matching edge, stars with any number of leaves receive a partial credit, and links on three positions contribute through their wedges (\cref{sec:sharper}).

\subsection{Related work}
\emph{Methods.} The dependence of the mean size of a hard-core configuration on the activity is the starting point of the occupancy method of Davies, Jenssen, Perkins and Roberts~\cite{occ}, and hard-core models on hypergraphs and their occupancy and variance fractions are studied with cluster expansion methods in~\cite{zx}. Our Gibbs measure allows repeated labels with factorial weights, and instead of the occupancy fraction we follow a normalized failure probability from the empty configuration to the configurations of maximum size. Our probabilistic framework draws on the Campbell--Mecke formula and on higher-order Palm distributions from stochastic geometry~\cite[Chapters~1 and~9]{bb}, \cite[Chapter~4]{last}. Conditioning the Poisson sample on feasibility turns these formulas into the insertion identities of \cref{sec:flow}. Poisson conditioning, Palm measures and the hard-core model are thus standard tools. The new ingredients here are the identity \eqref{eq:flow}, which splits the decrease of the normalized failure probability into a repair deficit and a regression residual and so relates insertability to the combinatorial structure of local obstructions, and the use of a maximal heavy subset of a typical edge in place of a bounded codegree hypothesis.

\emph{Problems.} For graphs, the case $r=2$ of our problem is settled by Tur\'an's theorem, and the related question of independence in $K_r$-free graphs of given average degree, the conjecture of Ajtai, Erd\H{o}s, Koml\'os and Szemer\'edi, is addressed in~\cite{oai-indep}. The distinction between complete and arbitrary forbidden hypergraphs matters here. Chen, Hou and Liu~\cite{chl} proved that every nonempty $r$-graph $F$ satisfies $1-\pi(F)\ge c_r|E(F)|^{-(r-1)/r}$, where $\pi$ is the Tur\'an density, with an exponent that is optimal for complete hypergraphs. A Tur\'an $(n,a+1,r)$-system is the complement of a $K^{(r)}_{a+1}$-free $r$-graph, so taking $F=K^{(r)}_{a+1}$ gives the correct power $a^{1-r}$ and a lower bound on $t_*(r)$ of the form $c_r/(r!)^{1/r}$. Our question concerns the coefficient of this power for cliques. The results of Pikhurko and of Liu and Pikhurko~\cite{pikhurko,lp} concern upper bounds when the uniformity grows.

\subsection{Organization}
\Cref{sec:patterns} reduces the problem to patterns. \Cref{sec:flow} proves the differential identity. \Cref{sec:general} proves \cref{thm:main} for every $r$. \Cref{sec:triples,sec:dual,sec:completion} give the estimate for triples: void bounds and matchings, the second difference, and the certified completion. \Cref{sec:sharper} sharpens it with thinned matchings, stars and wedges; it uses \cref{sec:triples,sec:dual} but not \cref{sec:completion}, so a reader interested only in the constant $40/111$ may skip \cref{sec:completion}. \Cref{sec:conditional} proves \cref{thm:conditional-intro}. \Cref{sec:limits} records consequences and limits of the method. Appendix~\ref{app:verify} describes the computer verification.

\section{Patterns and the reduction}\label{sec:patterns}

\begin{definition}
Let $\X$ be a finite set and $r\ge2$. A \emph{pattern} is a symmetric function $W\colon\X^r\to\{0,1\}$ with $W(i,\ldots,i)=1$ for every $i\in\X$. A \emph{list} is a finite sequence of positions carrying labels in $\X$; distinct positions may carry the same label. A list is \emph{feasible} if $W$ vanishes on the labels of every $r$ distinct positions. Write $A=A(W)$ for the maximum length of a feasible list. Each label occurs at most $\ell$ times in a feasible list, so $\ell\le A\le\ell|\X|$. For a probability vector $x$ on $\X$ put
\[
 p=p(W,x)=\int W\,\dd x^{\otimes r}>0 .
\]
\end{definition}

\begin{lemma}\label{lem:reduction}
For every $r\ge2$:
\begin{enumerate}
\item for every pattern $W$ and law $x$ one has $t(A+1,r)\le p$;
\item for every $a\ge\ell$ one has $a^{\ell}\,t(a+1,r)\ge\inf_{W,x}A^\ell p$.
\end{enumerate}
In particular $\inf_{a\ge\ell}a^\ell t(a+1,r)=\inf_{W,x}A^\ell p$ and $r!\,t_*(r)\ge\inf_{W,x}A^\ell p$. In computing the infimum one may assume that $x_i>0$ for every $i$ and that
\begin{equation}\label{eq:regular}
 \int W(i,b)\,\dd x^{\otimes\ell}(b)=p\qquad\text{for every } i\in\X .
\end{equation}
\end{lemma}

\begin{proof}
(1) Split $n$ vertices into classes $(V_i)_{i\in\X}$ with $|V_i|/n\to x_i$, and make an $r$-set of distinct vertices an edge if $W$ equals one on its labels. An independent set gives a feasible list, so the independence number is at most $A$, and the number of edges divided by $\binom nr$ tends to $p$.

(2) Take a Tur\'an $(n,a+1,r)$-system with $T(n,a+1,r)$ edges, use its vertices as labels with the uniform law, and let $W$ equal one on edges and on all tuples with a repeated label. A feasible list of length at least $r$ consists of distinct vertices forming an independent set, and a shorter list has length at most $r-1\le a$. Hence $A\le a$, and
\[
 p\le \frac{r!\,T(n,a+1,r)}{n^r}+\binom r2\frac1n .
\]
Hence $\inf A^\ell p\le a^\ell\big(r!T(n,a+1,r)/n^r+\binom r2/n\big)$, and letting $n\to\infty$ at fixed $a$ gives $a^\ell t(a+1,r)\ge\inf A^\ell p$, since $r!\,T(n,a+1,r)/n^r\to t(a+1,r)$. The two statements give the equality of infima, and \eqref{eq:tstar} together with (2) gives the bound on $t_*(r)$.

For the regularity statement fix $W$ and minimize the polynomial $p(W,\cdot)$ over the closed simplex. Restrict $W$ to the support of a minimizer $x$. Neither $A$ nor $p$ increases. On the support, the partial derivatives of $p$ equal $r\int W(i,b)\,\dd x^{\otimes\ell}(b)$, and by the Lagrange condition they are equal. Their $x$-weighted average is $rp$, which gives \eqref{eq:regular}.
\end{proof}

We call a pair $(W,x)$ with full support and \eqref{eq:regular} \emph{regular}, and assume regularity from now on. We write $\dd a$ for integration of a label $a$ against $x$, and similarly for tuples. The \emph{edge Palm law} $\PP^*$ is the law on $\X^r$ with density $W/p$ with respect to $x^{\otimes r}$; it is the law of $r$ independent labels conditioned to form a forbidden edge. The terminology follows the Palm approach of stochastic geometry, in which a random configuration is viewed from a typical point or tuple~\cite[Chapter~9]{bb}; here the distinguished object is a typical forbidden edge. By symmetry and \eqref{eq:regular}, every coordinate has law $x$ under $\PP^*$. Set
\begin{equation}\label{eq:kernels}
 h=p^{1/\ell},\qquad
 K_j(y)=\int W(y,b)\,\dd x^{\otimes(r-j)}(b)\quad(y\in\X^j,\ 1\le j\le r).
\end{equation}
Then $K_1\equiv p$, $K_r=W$, and $K_j/p$ is the Palm density of any $j$ coordinates. Only $K_1$ is fixed by regularity; a single value $K_j(y)$ with $j\ge2$ may be as large as one. The scaling $h$ is chosen so that $h^{r-j}$ is the natural scale of $K_j$ for completions at activity $z=t/h$ (for independent labels one has $\int K_j\,\dd x^{\otimes j}=p$), and we call $K_j(y)/h^{r-j}$ the normalized codegree of $y$.

\section{Poisson insertion and a differential identity}\label{sec:flow}

\subsection{The Gibbs list}
Fix a regular pair $(W,x)$. For $z>0$ let $n=(n_i)_{i\in\X}$ be independent Poisson counts with means $zx_i$, viewed as a list of $N=\sum_in_i$ positions, and let $G$ be the event that this list is feasible. Let $\mu_t$ be the law of $n$ conditioned on $G$, where
\[
 t=zh .
\]
Explicitly, $\mu_t(n)$ is proportional to $\1_G(n)\prod_i(zx_i)^{n_i}/n_i!$. The normalizing constant is a polynomial in $z$ of degree $A$ with positive coefficients, since every feasible list has length at most $A$. For a list $n$ and label $a$ write $n+a$ for the list with one more position of label $a$, and $G(n+a)$ for the event that it is feasible. Put
\[
 U(n)=\int\1_{G(n+a)}\,\dd a ,
\]
the $x$-mass of insertable labels. The identities below are finite, feasibility-conditioned counterparts of the reduced Campbell formulas and of the Slivnyak--Mecke theorem for Poisson processes~\cite[Chapters~1 and~9]{bb}; because of the conditioning on $G$ they are proved directly rather than deduced from those results. Throughout, a function of a list is a function of its count vector, that is, it is invariant under permutations of the positions; sums over positions, as in \eqref{eq:insertion} below and in the statistic $S$ of \cref{sec:dual}, are taken over all positions and are therefore of this form.

\begin{lemma}[Insertion identity]\label{lem:insertion}
For every function $F$ of a list and a label,
\begin{equation}\label{eq:insertion}
 \E_{\mu_t}\sum_{j=1}^{N}F(n-e_{i_j},i_j)=z\,\E_{\mu_t}\int\1_{G(n+a)}F(n,a)\,\dd a,
\end{equation}
where $i_j$ is the label of position $j$ and $n-e_{i_j}$ is the list with this position removed.
\end{lemma}

\begin{proof}
The left side equals $\sum_i\E_{\mu_t}[n_iF(n-e_i,i)]$. With $w(n)=\prod_i(zx_i)^{n_i}/n_i!$ one has $n_iw(n)=zx_iw(n-e_i)$. Substituting $m=n-e_i$ and using that $G(m+e_i)$ implies $G(m)$ gives the right side.
\end{proof}

Applying \eqref{eq:insertion} $j$ times, for every bounded or nonnegative $F$,
\begin{equation}\label{eq:iterated}
 \E_{\mu_t}\sum_{(p_1,\ldots,p_j)}F(n-p_1-\cdots-p_j;\,y_{p_1},\ldots,y_{p_j})
 =z^j\int\E_{\mu_t}\big[\1_{G(n+y_1+\cdots+y_j)}F(n;y)\big]\,\dd x^{\otimes j}(y),
\end{equation}
where the sum is over ordered $j$-tuples of distinct positions and $y_p$ denotes the label of position $p$. For $y\in\X^j$ let
\[
 Z_t(y)=\mu_t\big(G(n+y_1+\cdots+y_j)\big)
\]
be the probability that $y$ can be inserted simultaneously. If $F$ depends only on the inserted labels, the right side of \eqref{eq:iterated} is $z^j\int F(y)Z_t(y)\,\dd x^{\otimes j}(y)$, and if moreover $F\ge0$ it is at most $z^j\int F\,\dd x^{\otimes j}$. Every application of this upper bound below has a nonnegative integrand.

\subsection{Repairs and the residual}
Put
\[
 w=w(t)=\E_{\mu_t}U,\qquad q=1-w,\qquad u=tq'(t),\qquad
 R(t)=\frac{\ell!\,q}{t^\ell w^\ell}.
\]
A fresh root of law $x$, independent of the list, has an $\ell$-uniform \emph{link} on the positions of the list: its edges are the $\ell$-sets of positions that complete a forbidden edge with the root. The root is insertable if and only if its link is empty. Let $D(t)$ be the probability that the link contains two disjoint edges. A deletion of a position \emph{repairs} a failed insertion if the root becomes insertable after the deletion; this happens if and only if the position lies in every link edge. Let $\Pdel$ be the expected number of repairs, counted as zero when the root is insertable, and define
\[
 \Delta=\ell q-\Pdel,\qquad
 \Vres=\min_{\xi\in\mathbb R}\Var_{\mu_t}(U-\xi N).
\]

\begin{figure}[t]
\centering
\begin{tikzpicture}[v/.style={circle,draw,fill=white,inner sep=1.6pt},every label/.style={font=\footnotesize}]
\begin{scope}
 \node[v] (a) at (0,0) {}; \node[v] (b) at (1,0) {};
 \draw (a)--(b);
 \node[font=\small] at (0.5,-0.9) {(a) single edge};
\end{scope}
\begin{scope}[xshift=3cm]
 \node[v] (c) at (0.5,0) {}; \node[v] (l1) at (0,0.6) {}; \node[v] (l2) at (1,0.6) {}; \node[v] (l3) at (0.5,-0.6) {};
 \draw (c)--(l1) (c)--(l2) (c)--(l3);
 \node[font=\small] at (0.5,-0.9) {(b) star};
\end{scope}
\begin{scope}[xshift=6cm]
 \node[v] (p) at (0,0.4) {}; \node[v] (q) at (1,0.4) {}; \node[v] (u) at (0,-0.4) {}; \node[v] (w) at (1,-0.4) {};
 \draw (p)--(q) (u)--(w);
 \node[font=\small] at (0.5,-0.9) {(c) two disjoint edges};
\end{scope}
\begin{scope}[xshift=9.4cm]
 \node[v] (x1) at (0,-0.4) {}; \node[v] (x2) at (1,-0.4) {}; \node[v] (x3) at (0.5,0.45) {};
 \draw (x1)--(x2)--(x3)--(x1);
 \node[font=\small] at (0.5,-0.9) {(d) triangle};
\end{scope}
\end{tikzpicture}
\caption{Links of a root that cannot be inserted, for triples. Vertices are positions of the list, and each segment is a pair of positions that forms a forbidden triple with the root. A repair is a position lying in every link edge. The single edge has two repairs, the star has one, and two disjoint edges and the triangle have none, so the repair deficits $2-\#\text{repairs}$ are $0$, $1$, $2$ and $2$. The bound $\Delta\ge\ell D$ of Lemma~\ref{lem:flow} detects only (c); the triangle has the largest deficit without two disjoint edges.}
\label{fig:repairs}
\end{figure}
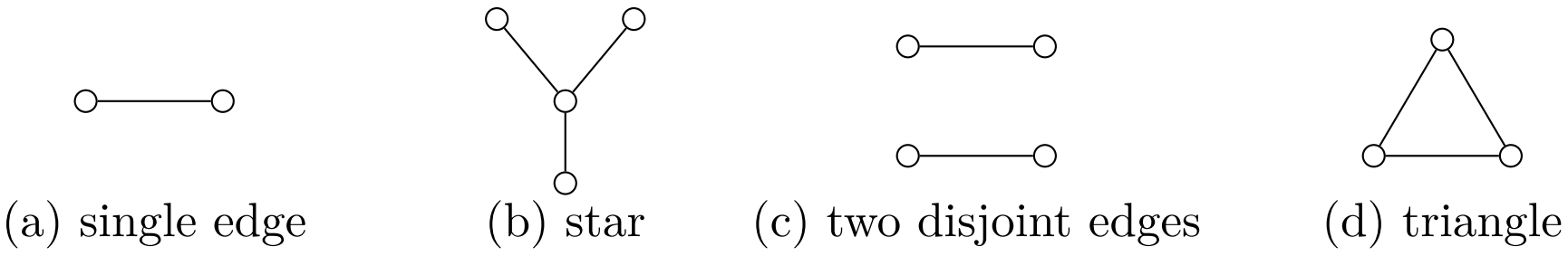

\Cref{fig:repairs} shows four links for triples, where $\ell=2$; they realize all three values $0$, $1$ and $2$ of $\ell\,\1_{\rm fail}-\#\text{repairs}$.

\begin{lemma}\label{lem:flow}
For every $t>0$ one has $\Delta\ge\ell D(t)\ge0$, $w-u\ge w^{\ell+1}$, and
\begin{equation}\label{eq:flow}
 -tR'(t)=\frac{\ell!\,(w-u)}{t^\ell w^{\ell+1}}\big(\Delta+z\Vres\big)\ \ge\ \frac{\ell!\,\ell}{t^\ell}D(t).
\end{equation}
Moreover $R(0+)=1$ and $R(\infty)=\ell!/(A^\ell p)$, so for every $s>0$
\begin{equation}\label{eq:integral}
 1-\frac{\ell!}{A^\ell p}\ \ge\ 1-R(s)+\ell!\,\ell\int_s^\infty D(t)\,t^{-\ell-1}\,\dd t .
\end{equation}
\end{lemma}

\begin{proof}
\emph{Moments.} Since $\mu_t(n)\propto z^N\times(\text{terms free of }z)$, differentiation with respect to $\log t=\log z+\mathrm{const}$ of the expectation of a function of $n$ gives its covariance with $N$. Hence $u=-t w'(t)=-\Cov(N,U)$. Taking $F(n,a)=1$ in \eqref{eq:insertion} gives $\E N=zw$, and differentiating,
\[
 \Var N=\frac{\dd(zw)}{\dd\log z}=zw-zu=z(w-u).
\]
This is positive because the empty list and every singleton list have positive mass.

\emph{The deletion count.} For a list $n$ and label $a$, the number of positions whose deletion leaves $a$ insertable is $N\1_{G(n+a)}$ plus the number of repairs. Integrating over $a$, $\sum_jU(n-e_{i_j})=NU(n)+\Pdel(n)$, where $\Pdel(n)$ is the expected number of repairs for a fresh root. By \eqref{eq:insertion} with $F(n,a)=U(n)$, the expectation of the left side is $z\E U^2$. Therefore
\[
 \Pdel=z\E U^2-\E[NU]=z\Var U+zw^2-(\Cov(N,U)+zw\cdot w)=u+z\Var U .
\]
Regression of $U$ on $N$ gives $\Var U=\Vres+\Cov(N,U)^2/\Var N=\Vres+u^2/(z(w-u))$, hence
\begin{equation}\label{eq:pdel}
 \Pdel=\frac{uw}{w-u}+z\Vres .
\end{equation}

\emph{The repair deficit.} Fix the list and the root. If the root fails, its link is nonempty, every repair lies in a fixed link edge, and so there are at most $\ell$ repairs. If the link has two disjoint edges there is no repair. Thus $\ell\,\1_{\rm fail}-\#\text{repairs}\ge\ell\,\1_{\text{two disjoint edges}}$, and taking expectations gives $\Delta\ge\ell D(t)$.

\emph{The bound on $w-u$.} From \eqref{eq:pdel} and $\Delta\ge0$ we get $uw\le\ell q(w-u)$, so $u\le\ell qw/(w+\ell q)$ and
\[
 w-u\ \ge\ \frac{w^2}{w+\ell q}=\frac{w^2}{1+(\ell-1)q}\ \ge\ w^{\ell+1},
\]
where the last step is $(1-q)^{-(\ell-1)}\ge1+(\ell-1)q$.

\emph{The derivative.} Logarithmic differentiation gives
\[
 -tR'(t)=\frac{\ell!}{t^\ell w^\ell}\Big(\ell q-u-\frac{\ell qu}{w}\Big),
\]
and by \eqref{eq:pdel} the bracket equals $\frac{w-u}{w}\big(\ell q-\frac{uw}{w-u}\big)=\frac{w-u}{w}(\Delta+z\Vres)$. This is \eqref{eq:flow}; the inequality there uses $\Vres\ge0$, $\Delta\ge\ell D$ and $w-u\ge w^{\ell+1}$.

\emph{Endpoints.} As $t\downarrow0$, a failure requires at least $\ell$ positions; the expected number of $\ell$-sets completing the root is $t^\ell/\ell!$ to first order, and configurations with more than $\ell$ positions contribute $O(t^{\ell+1})$. Hence $q=t^\ell/\ell!+O(t^{\ell+1})$ and $R(0+)=1$. As $t\to\infty$ the measure concentrates on lists of length $A$, the leading term of the partition polynomial, so $\E N=zw\to A$. Hence $tw=h\,zw\to hA$, $q\to1$, and $R(t)\to\ell!/(h^\ell A^\ell)=\ell!/(A^\ell p)$. Integrating \eqref{eq:flow} over $[s,\infty)$ gives \eqref{eq:integral}.
\end{proof}

\subsection{Failure of tuples}
Let
\[
 L(t)=\E^*\big[1-Z_t(X_1,\ldots,X_\ell)\big]
\]
be the probability that the first $\ell$ coordinates of a Palm edge cannot be inserted simultaneously. If a tuple cannot be inserted, neither can any tuple containing it. Since the Palm law is exchangeable, for every $j\le\ell$ the probability that $j$ Palm coordinates cannot be inserted is at most $L(t)$. The root fails only if some $\ell$-set of positions completes it, so by \eqref{eq:iterated} with $j=\ell$,
\begin{equation}\label{eq:loss}
 q\le\frac{z^\ell}{\ell!}\int W(a,y)Z_t(y)\,\dd a\,\dd y=\frac{t^\ell}{\ell!}\big(1-L(t)\big),
 \qquad
 1-R(t)\ge L(t)-\frac{\ell\,t^\ell}{\ell!}.
\end{equation}
For the second inequality, the first gives $Rw^\ell\le1-L$. Since $R$ is nonincreasing by \eqref{eq:flow} and $R(0+)=1$, we have $R\le1$, and $1-w^\ell\le\ell q\le\ell t^\ell/\ell!$. Hence $1-R=1-Rw^\ell-R(1-w^\ell)\ge L-\ell t^\ell/\ell!$.

\section{A quantitative gap for every fixed uniformity}\label{sec:general}

Fix $r\ge3$ and put
\begin{equation}\label{eq:constants}
 s_r=(4r)^{-6},\qquad d_j=(4r)^{-j}\quad(2\le j\le\ell).
\end{equation}
A set of $j$ coordinates of a Palm edge, $2\le j\le\ell$, is \emph{heavy} if $K_j>d_jh^{r-j}$ on its labels. An edge is \emph{light} if it has no heavy subset. The threshold depends on $j$: a heavy set of size $j$ needs only $r-j$ further positions to be completed, and the resulting power of $t$ compensates for the smaller threshold $d_j$. Since every edge is light or not, at least one of the following two lemmas applies.

\subsection{A maximal heavy subset}

\begin{lemma}\label{lem:heavy}
If the Palm probability that an edge is not light is at least $1/4$, then
\[
 L(t)\ \ge\ \frac{2\ell\,t^\ell}{\ell!}\qquad\text{for }0<t\le s_r .
\]
\end{lemma}

\begin{proof}
Every edge that is not light has an inclusion-maximal heavy subset. There are $\ell-1<r$ possible sizes, so for some $j\in[2,\ell]$ a maximal heavy subset of size $j$ exists with Palm probability at least $1/(4r)$. Since $\PP^*$ is exchangeable and there are $\binom rj\le r^j$ subsets of size $j$, the first $j$ coordinates form a maximal heavy subset with probability
\[
 \alpha\ \ge\ \frac1{4r\binom rj}\ \ge\ \frac1{4r^{j+1}} .
\]
Put $m=r-j$, so $1\le m\le\ell-1$ and $m+j-1=\ell$. Write $y\in\X^j$ for the first $j$ labels and $b\in\X^m$ for the completion, and let
\begin{gather*}
 F(y,b)=W(y,b)\,\1\{y\text{ is a maximal heavy subset of the edge }(y,b)\},\\
 K=K_j(y),\qquad K'(y)=\int F(y,b)\,\dd b .
\end{gather*}
Then $F$ is symmetric in $b$, $F\le W$ and $\int K'\,\dd y=\alpha p$. If $F(y,b)\ne0$ and $1\le i<m$, the subset formed by $y$ and $b_1,\ldots,b_i$ has size $j+i\le\ell$ and is not heavy by maximality, so
\begin{equation}\label{eq:partial}
 \int F(y,b_1,\ldots,b_i,c)\,\dd c\ \le\ K_{j+i}(y,b_1,\ldots,b_i)\ \le\ d_{j+i}h^{m-i}.
\end{equation}

Sample $y$ with density $K/p$, independently of the Gibbs list, and let $T_y$ be the sum of $F(y,\cdot)$ over ordered $m$-tuples of distinct positions of the list. Put $Y=T_y/(z^mK)$. If $Y>0$, some $m$ positions complete $y$ to a forbidden edge, so $y$ cannot be inserted. The law of $y$ is the Palm marginal of $j\le\ell$ coordinates, so $\PP(Y>0)\le L(t)$. By \eqref{eq:iterated},
\[
 \E Y=\frac1p\iint F(y,b)Z_t(b)\,\dd y\,\dd b
 \ \ge\ \alpha-\frac1p\iint W(y,b)\big(1-Z_t(b)\big)\,\dd y\,\dd b\ \ge\ \alpha-L(t),
\]
since the last integral is the failure probability of $m\le\ell$ Palm coordinates.

For the second moment fix $y$ with $K'(y)>0$; then $y$ is heavy, so $K>d_jh^m$. Expand $T_y^2$ as a sum over pairs of ordered $m$-tuples, and group the pairs by the number $i$ of shared positions. There are $\binom mi^2i!$ ways to identify $i$ coordinates of the first tuple with $i$ coordinates of the second. Discarding the insertion indicator, \eqref{eq:iterated} bounds the contribution of each identification, after division by $z^{2m}K^2$, by $z^{-i}K^{-2}$ times the corresponding integral of $F(y,b)F(y,b')$. This integral equals $(K')^2$ for $i=0$. For $0<i<m$ it is at most $K'd_{j+i}h^{m-i}\le K'h^{m-i}$, by integrating first the $m-i$ unshared coordinates of $b'$ with \eqref{eq:partial}. For $i=m$ it is at most $K'$. Using $K'\le K$ for $i=0$ and $K>d_jh^m$ otherwise, every contribution is at most $\frac{K'}{Kd_j}t^{-i}$, so
\[
 \E[Y^2\mid y]\ \le\ \frac{K'}{Kd_j}\sum_{i=0}^m\binom mi^2i!\,t^{-i}
 =\frac{K'}{Kd_j}\,\frac{m!}{t^m}\sum_{a=0}^m\binom ma\frac{t^a}{a!}
 \ \le\ \frac{K'}{Kd_j}\,\frac{3\,m!}{t^m},
\]
because $\sum_a\binom mat^a/a!\le e^{mt}<3$ for $t\le s_r$. The bound also holds when $K'(y)=0$, since then $Y=0$. Averaging over $y$ with density $K/p$ gives $\E[K'/K]=\alpha$, hence $\E Y^2\le3\,m!\,\alpha/(d_jt^m)$.

If $L(t)<\alpha/2$, then $\E Y\ge\alpha/2$, and the Cauchy--Schwarz inequality $(\E Y)^2\le\PP(Y>0)\E Y^2$ gives
\[
 L(t)\ \ge\ \frac{\alpha\,d_j\,t^m}{12\,m!}.
\]
This also holds if $L(t)\ge\alpha/2$. It remains to compare with $2\ell t^\ell/\ell!$. Since $m!\le\ell!$ and $\ell-m=j-1$, it suffices that $t^{j-1}\le\alpha d_j/(24\ell)$. Now $\alpha d_j/(24\ell)\ge[96\,r^{j+2}(4r)^j]^{-1}$, and for $t\le s_r$,
\[
 t^{j-1}\le(4r)^{-6(j-1)}\le\big[96\,r^{j+2}(4r)^j\big]^{-1},
\]
which is equivalent to $96\,r^{j+2}\le(4r)^{5j-6}$. For $j=2$ this reads $96\le4^4$, and for $j\ge3$ it follows from $5j-6\ge j+2$ and $4^{5j-6}\ge4^9>96$.
\end{proof}

\subsection{Two light edges through a common root}

\begin{lemma}\label{lem:light}
If the Palm probability of light edges is at least $3/4$, then for $0<t\le s_r$,
\[
 D(t)\ \ge\ \frac{t^{2\ell}}{8(\ell!)^2}.
\]
\end{lemma}

\begin{proof}
Let $W^{\rm lt}\le W$ be the indicator of a light forbidden edge. For a root $v$ and two ordered $\ell$-tuples $a,b$ define the measure
\[
 \dd\nu=p^{-2}\,W^{\rm lt}(v,a)\,W^{\rm lt}(v,b)\,\dd v\,\dd a\,\dd b .
\]
By Jensen's inequality and \eqref{eq:regular}, $9/16\le\nu(1)\le1$. For fixed $v$, the function $W^{\rm lt}(v,\cdot)/p$ is a subprobability density of a group of $\ell$ labels. For $y\in\X^i$ let $K^{\rm lt}_{i+1}(v,y)=\int W^{\rm lt}(v,y,b)\,\dd x^{\otimes(\ell-i)}(b)$, so that $K^{\rm lt}_{i+1}(v,\cdot)/p$ is the marginal density of this group on $i$ of its labels. For $i<\ell$, a nonzero integrand forces the root together with these $i$ labels to be a subset of size $i+1\in[2,\ell]$ of a light edge, which is not heavy; hence
\[
 \frac{K^{\rm lt}_{i+1}(v,y)}p\ \le\ \frac{\1\{K_{i+1}(v,y)\le d_{i+1}h^{\ell-i}\}\,K_{i+1}(v,y)}{p}\ \le\ d_{i+1}h^{-i}\qquad(1\le i<\ell).
\]
For $i=\ell$ the density is $W^{\rm lt}(v,y)/p\le h^{-\ell}$. (The unrestricted ratio $K_{i+1}/p$ need not be at most $h^{-i}$, but only these two bounds are used.)

We call $v$, the $\ell$ positions of $a$ and the $\ell$ positions of $b$ the $2\ell+1$ \emph{marked} positions. We claim that for every set $S$ of $j$ marked positions with $2\le j\le r$, other than the two prescribed edges $\{v\}\cup a$ and $\{v\}\cup b$,
\begin{equation}\label{eq:mixed}
 \int K_j(S)\,\dd\nu\ \le\ (4r)^{-j}h^{r-j},
\end{equation}
where $K_j(S)$ is evaluated at the labels of $S$. If $S$ lies inside one prescribed edge then $j\le\ell$, and the bound follows from lightness, $K_j(S)\le d_jh^{r-j}$, and $\nu(1)\le1$. Otherwise $S$ meets both groups. Since $j\le r<2\ell$, one group, say $b$, contributes $i$ positions with $1\le i<\ell$. Integrating over the labels of $b$, the marginal bound gives a factor at most $p\,d_{i+1}h^{-i}$ and turns $K_j(S)$ into $K_{j-i}(S')$, where $S'=S\setminus b$ is a nonempty subset of the edge $\{v\}\cup a$ of size $j-i\le\ell$. If $j-i\ge2$, lightness gives $K_{j-i}(S')\le d_{j-i}h^{r-j+i}$ and $d_{i+1}d_{j-i}=(4r)^{-j-1}$. If $j-i=1$, then $K_1(S')=h^{r-1}$ by \eqref{eq:regular} and $d_{i+1}=(4r)^{-j}$. The remaining factor $p^{-1}\int W^{\rm lt}(v,a)\,\dd v\,\dd a$ is at most one. This gives \eqref{eq:mixed}, including the case $j=r$, where $K_r(S)=W(S)$.

Now insert the $2\ell$ positions of $a$ and $b$ into the Gibbs list using \eqref{eq:iterated}, with an independent root $v$. Consider the event $E$ that the only forbidden edges among the marked positions and the positions of the list are the two prescribed ones. On $E$ the enlarged list is feasible and the link of $v$ consists of exactly the two disjoint edges $a$ and $b$. A forbidden edge other than the prescribed ones uses some set $S$ of $j\ge1$ marked positions and $r-j$ positions of the list; $j=0$ is excluded by feasibility of the list. By \eqref{eq:iterated} the expected number of completions of $S$ from the list is at most $z^{r-j}K_j(S)/(r-j)!$. For $j=1$ this is $t^\ell/\ell!$, and there are $2\ell+1$ such $S$. For $2\le j\le r$ it integrates against $\nu$ to at most $(4r)^{-j}t^{r-j}\le(4r)^{-j}$ by \eqref{eq:mixed}, and there are $\binom{2\ell+1}j\le(2r)^j/j!$ such $S$. Hence the $\nu$-mass where $E$ fails is at most
\[
 (2\ell+1)\frac{t^\ell}{\ell!}+\sum_{j=2}^{r}\binom{2\ell+1}{j}(4r)^{-j}
 \ \le\ \frac1{16}+\sum_{j\ge2}\frac{2^{-j}}{j!}
 =\frac1{16}+e^{1/2}-\frac32\ \le\ \frac1{16}+\frac14,
\]
and the mass of $E$ is at least $9/16-5/16=1/4$. On $E$ the unordered pair of link edges is unique and is counted $2(\ell!)^2$ times by the ordered tuples $(a,b)$. Since $z^{2\ell}p^2=t^{2\ell}$, we obtain $D(t)\ge t^{2\ell}/(4\cdot2(\ell!)^2)$.
\end{proof}

\subsection{Proof of \texorpdfstring{\cref{thm:main}}{Theorem 1.1} for general \texorpdfstring{$r$}{r}}
Let $(W,x)$ be regular. If the edges that are not light have Palm probability at least $1/4$, then by monotonicity of $R$, \eqref{eq:loss} and Lemma~\ref{lem:heavy},
\[
 1-R(\infty)\ \ge\ 1-R(s_r)\ \ge\ L(s_r)-\frac{\ell s_r^\ell}{\ell!}\ \ge\ \frac{\ell s_r^\ell}{\ell!}.
\]
Otherwise light edges have Palm probability at least $3/4$, and \eqref{eq:integral} with $s\downarrow0$ and Lemma~\ref{lem:light} give
\[
 1-R(\infty)\ \ge\ \ell!\,\ell\int_0^{s_r}\frac{t^{\ell-1}}{8(\ell!)^2}\,\dd t=\frac{s_r^\ell}{8\,\ell!}.
\]
In both cases $1-R(\infty)\ge s_r^\ell/(8\ell!)=\varepsilon_r$, that is, $A^\ell p=\ell!/R(\infty)\ge\ell!/(1-\varepsilon_r)$. By Lemma~\ref{lem:reduction}(2), $a^\ell t(a+1,r)\ge\ell!/(1-\varepsilon_r)$ for every $a\ge\ell$, which is \eqref{eq:main}, and $t_*(r)\ge\ell!/(r!(1-\varepsilon_r))=1/(r(1-\varepsilon_r))$. \qed

\section{Triples: void probabilities and matchings}\label{sec:triples}

\paragraph{Where the general argument loses information.} The proof of \cref{thm:main} for general $r$ is complete. For triples we now recover part of what it discards, which happens in three places. The heavy case of \cref{sec:general} uses the codegrees only through a threshold. The light case counts one obstruction to repair, a pair of disjoint link edges, and only on the event that these are the only obstructions. The residual $z\Vres$ in \eqref{eq:flow} is dropped altogether. \Cref{sec:triples,sec:dual,sec:completion} treat these losses in turn. Void probabilities (\cref{sec:void,sec:initial}) keep the size of the codegrees, and a stopping rule (\cref{sec:stopping}) counts two disjoint link edges without multiplicity. A second-order insertion statistic (\cref{sec:dual}) bounds the residual from below. \Cref{sec:completion} combines these estimates, which are effective in different ranges of codegrees, through a mixture over cutoffs, and reduces the claim to an inequality in one real variable.

From now on $r=3$, $\ell=2$, $h=\sqrt p$ and $K=K_2$. Thus $K(a,b)=\int W(a,b,c)\,\dd c$, $\int K(a,b)\,\dd b=p$, and the Palm density of a pair is $K/p$. Let
\[
 k(a,b)=K(a,b)/h
\]
be the normalized pair codegree. For a Palm edge $(a,b,c)$ write $k_1,k_2,k_3$ for the normalized codegrees of its three pairs, $\sigma=k_1+k_2+k_3$, and $m=\max_ik_i$. For a function $g$ of a pair, $\iint g\,\dd a\,\dd b=h\,\E^*[g(a,b)/k(a,b)]$ whenever $g$ vanishes where $k=0$.

\subsection{Product inequalities}\label{sec:void}
Let $\Pi$ be a product of Poisson laws on $\mathbb N^{I}$ for a finite index set $I$. A function of the counts is \emph{decreasing} if it is nonincreasing in every count, and an event is decreasing if its indicator is. The event $G$ is decreasing, and so are all events below that require certain positions to be absent.

\begin{lemma}[Harris's inequality and conditioning]\label{lem:harris}
The following hold under $\Pi$.
\begin{enumerate}
\item If $F_1,F_2$ are bounded decreasing functions, then
\[
 \E_\Pi[F_1F_2]\ge\E_\Pi F_1\,\E_\Pi F_2 .
\]
In particular, for decreasing events $A_1,\ldots,A_k$ one has $\Pi(A_1\cap\cdots\cap A_k)\ge\prod_i\Pi(A_i)$.
\item If $A$ and $B$ are decreasing events and $\Pi(B)>0$, then $\Pi(A\mid B)\ge\Pi(A)$.
\end{enumerate}
\end{lemma}

\begin{proof}
(1) For one coordinate let $X,X'$ be independent with the same law. Then $(F_1(X)-F_1(X'))(F_2(X)-F_2(X'))\ge0$, and taking expectations gives the claim. For coordinates $X_1,\ldots,X_m$ argue by induction on $m$. Let $\mathcal F=\sigma(X_1,\ldots,X_{m-1})$. Given $\mathcal F$, both $F_1$ and $F_2$ are decreasing functions of $X_m$, and $X_m$ is independent of $\mathcal F$, so the one-coordinate case gives $\E[F_1F_2\mid\mathcal F]\ge\E[F_1\mid\mathcal F]\,\E[F_2\mid\mathcal F]$. By independence, $\E[F_i\mid\mathcal F]=\int F_i(X_1,\ldots,X_{m-1},y)\,\Pi_m(\dd y)$, a decreasing function of $X_1,\ldots,X_{m-1}$. The induction hypothesis applied to these two functions gives $\E[F_1F_2]\ge\E F_1\,\E F_2$. This is Harris's inequality~\cite{harris}; the second statement follows by induction on $k$. (2) Apply (1) to $\1_A$ and $\1_B$ and divide by $\Pi(B)$.
\end{proof}

We use only these two statements under the product law $\Pi$. In particular, a lower bound $\Pi(A)\ge c$ for a decreasing event $A$ gives $\mu_t(A)\ge c$ by (2) with $B=G$, and lower bounds for several decreasing events multiply under $\Pi$ before conditioning. We do not use positive association of $\mu_t$ itself.

\begin{lemma}\label{lem:void}
Consider independent Poisson counts in which label $a$ has mean $u(a)x_a$, where $0\le u\le z$, possibly conditioned on $G$. Thus $u$ is a density with respect to $x$, and $\int_Ju=\int_Ju(a)\,\dd x(a)$ is the expected number of positions with label in $J$ under the unconditioned product law.
\begin{enumerate}
\item For a fixed label $c$, the probability that no two positions complete $c$ to a forbidden edge is at least $\exp(-\frac12\iint W(c,a,b)u(a)u(b)\,\dd a\,\dd b)\ge w_0=\exp(-t^2/2)$. In particular $w\ge w_0$.
\item For a set $J\subseteq\X$, the probability that no position has label in $J$ is at least $\exp(-\int_Ju)\ge\exp(-zx(J))$.
\item Under $\mu_t$, the probability that no position has label in $J$ is at most $\exp(-zw_0x(J))$.
\end{enumerate}
Products of the lower bounds in (1) and (2) bound the probabilities of the corresponding intersections under the product law with density $u$ and under that same law conditioned on $G$. Taking $u\equiv z$ gives the corresponding bounds under $\mu_t$.
\end{lemma}

\begin{proof}
(1) Consider first the product law. For distinct labels $a\ne b$ with means $m_1=u(a)x_a$ and $m_2=u(b)x_b$, the probability that not both are present is at least $\E e^{-m_2N_1}\ge e^{-m_1m_2}$: condition on the count $N_1$ of $a$, and use Jensen's inequality. For a single label $a$ with $W(c,a,a)=1$ the probability of at most one position is $e^{-m_1}(1+m_1)\ge e^{-m_1^2/2}$. Summing the exponents, $\sum W(c,a,b)m_am_b$ over ordered pairs of labels equals $\iint W(c,a,b)u(a)u(b)\,\dd a\,\dd b$. These are decreasing events. Lemma~\ref{lem:harris}(1) over the unordered pairs of labels gives at least $\exp(-\frac12\iint W(c,a,b)u(a)u(b)\,\dd a\,\dd b)$, and $u\le z$ bounds this below by $\exp(-\frac{z^2}2\iint W(c,a,b)\,\dd a\,\dd b)=\exp(-z^2p/2)=e^{-t^2/2}$. The bound passes to the conditioned law by Lemma~\ref{lem:harris}(2) with $B=G$, and $w\ge w_0$ follows by averaging over $c$. (2) is immediate.

(3) Multiply the means of the labels in $J$ by $y\in[0,1]$ and let $Z(y)$ be the corresponding partition function restricted to $G$. The void probability is $Z(0)/Z(1)$. By \eqref{eq:insertion} applied to the law with parameter $y$,
\[
 \frac{\dd}{\dd y}\log Z(y)=\frac1y\E_y[N_J]=z\int_J\PP_y\big(G(n+a)\big)\,\dd a\ \ge\ zw_0x(J),
\]
by (1) for the modified means. Integration over $y\in[0,1]$ gives the claim.
\end{proof}

For labels $a,b$ write $Z_{ab}=Z_t(a,b)$. Simultaneous insertion of $a$ and $b$ requires that no position has a label $c$ with $W(a,b,c)=1$; this set has $x$-mass $K(a,b)=hk(a,b)$. By Lemma~\ref{lem:void}(3),
\begin{equation}\label{eq:Zab}
 Z_{ab}\le\exp\big(-tw_0k(a,b)\big).
\end{equation}

\subsection{The initial estimate}\label{sec:initial}
Fix
\[
 s=0.0281,\qquad v=1-s^2/2 .
\]
Then $v\le w_0\le w$ at $t=s$. By \eqref{eq:loss} with $\ell=2$ and \eqref{eq:Zab}, $R(s)\le\E^*Z_{ab}/w^2\le\E^*e^{-svk(a,b)}/v^2$. By exchangeability $\E^*e^{-svk(a,b)}=\frac13\E^*\sum_ie^{-svk_i}$, and $\sum_i(1-e^{-svk_i})\ge1-e^{-sv\sigma}$. Therefore
\begin{equation}\label{eq:initial}
 1-R(s)\ \ge\ \tfrac13\E^*B(\sigma)-C,\qquad
 B(u)=\frac{1-e^{-svu}}{v^2},\qquad C=v^{-2}-1 .
\end{equation}

\subsection{Counting two disjoint link edges without multiplicity}\label{sec:stopping}
Fix a cutoff $0<d\le\tau$, where
\[
 \tau=0.75104
\]
is a cap used from \cref{sec:dual} on. Let $\beta$ be the Palm probability that $m>d$. Let $W^{\le d}(r_0,a,b)$ equal $W(r_0,a,b)$ if all three normalized pair codegrees of $(r_0,a,b)$ are at most $d$, and zero otherwise, and put
\[
 \lambda_d=\E^*\big[k(a,b)\,W^{\le d}\big]=\tfrac13\E^*\big[\sigma\1\{m\le d\}\big].
\]
We use the densities, relative to the product measure,
\[
 \psi_{r_0}(a,b)=\frac{W^{\le d}(r_0,a,b)}p,\qquad
 \bar\psi_{r_0}(a)=\int\psi_{r_0}(a,b)\,\dd b,\qquad
 |\psi_{r_0}|=\int\bar\psi_{r_0}(a)\,\dd a .
\]
By \eqref{eq:regular} and the definition of $W^{\le d}$,
\[
 0\le|\psi_{r_0}|\le1,\quad\int|\psi_{r_0}|\,\dd r_0=1-\beta,\quad
 \bar\psi_{r_0}(a)\le\frac{K(r_0,a)\1\{k(r_0,a)\le d\}}p\le\frac dh .
\]
Multiplying $\bar\psi_{r_0}(a)\le K(r_0,a)/p$ by $\bar\psi_{r_0}(a)$ and using the symmetry of $W^{\le d}$,
\begin{equation}\label{eq:psi2}
 \iint\bar\psi_{r_0}(a)^2\,\dd a\,\dd r_0\le\frac1p\iiint\psi_{r_0}(a,b)K(r_0,a)=\frac{\lambda_d}h,
\end{equation}
and for any of the three pairs of a triple, for instance
\begin{equation}\label{eq:firstmoment}
 \iiint\psi_{r_0}(a,b)\,K(a,b)\,\dd r_0\,\dd a\,\dd b=h\lambda_d .
\end{equation}

Prescribe two pairs $(a,b)$ and $(c,e)$ in the $W^{\le d}$-link of a root $r_0$, with the measure
\[
 \dd\nu=\psi_{r_0}(a,b)\,\psi_{r_0}(c,e)\,\dd r_0\,\dd a\,\dd b\,\dd c\,\dd e,
 \qquad \nu(1)=\int|\psi_{r_0}|^2\,\dd r_0\ge(1-\beta)^2 .
\]
Let $N_{\rm pm}\in\{1,2,3\}$ be the number of perfect matchings of the $W^{\le d}$-link of $r_0$ restricted to $\{a,b,c,e\}$. Restrict $\nu$ to the event that the four labels $a,b,c,e$ carry no forbidden triple, multiply by $1/N_{\rm pm}$, and call the result $\nu'$ and its mass $M=M(d)$.

\begin{lemma}\label{lem:M}
$M\ge(1-\beta)^2-5d\lambda_d$.
\end{lemma}

\begin{proof}
Each of the four triples among $a,b,c,e$ costs at most $d\lambda_d$. For $W(a,b,c)$, integrate out $e$, bound $\bar\psi_{r_0}(c)\le d/h$, integrate $c$ against $W(a,b,c)$ to get $K(a,b)$, and apply \eqref{eq:firstmoment}; the other triples are symmetric. Since $1-1/N\le(N-1)/2$ for $N=1,2,3$, and each alternative matching contains a specified cross pair, the factor $1/N_{\rm pm}$ costs at most half the $\nu$-mass where $W^{\le d}(r_0,a,c)=1$, plus half where $W^{\le d}(r_0,a,e)=1$. For the first, bound $\bar\psi_{r_0}(c)\le d/h$, integrate $c$ against $W(r_0,a,c)$, and use $\iint\bar\psi_{r_0}(a)K(r_0,a)=h\lambda_d$, which follows from \eqref{eq:firstmoment}; this gives at most $d\lambda_d$. The second is the same.
\end{proof}

Let $\Xi$ be the sum of $k$ over the ten pairs among $r_0,a,b,c,e$. Then $\int\Xi\,\dd\nu'\le\int\Xi\,\dd\nu\le10\lambda_d$. Indeed, for each of the two prescribed pairs and each of the four pairs containing the root, $|\psi_{r_0}|\le1$ and \eqref{eq:firstmoment} give at most $\lambda_d$. For each of the four cross pairs, $2uv\le u^2+v^2$, $\int K(a,c)\,\dd c=p$ and \eqref{eq:psi2} give
\[
 \frac1h\iiint\bar\psi_{r_0}(a)\bar\psi_{r_0}(c)K(a,c)\le\frac ph\iint\bar\psi_{r_0}(a)^2\le\lambda_d .
\]
Write $\Xi_o$ for the sum over the six pairs among $a,b,c,e$ and $\Xi_v$ for the sum over the four pairs containing $r_0$; thus $\int\Xi_o\,\dd\nu'\le6\lambda_d$ and $\int\Xi_v\,\dd\nu'\le4\lambda_d$.

\begin{lemma}\label{lem:matching}
With $\kappa=46/5$, for every $t>0$,
\begin{equation}\label{eq:matching}
 D(t)\ \ge\ \frac{t^4}8\,e^{-7t^2/3}\,M\exp\Big(-\frac{\kappa t\lambda_d}M\Big),
\end{equation}
where the right side is zero if $M=0$.
\end{lemma}

\begin{proof}
\emph{A stopping rule.} Mark every position of the list independently and uniformly in $[0,1]$. For a fresh root and a matching $\{\{a,b\},\{c,e\}\}$ of two disjoint edges of its $W^{\le d}$-link, let $u^\star$ be the largest mark among $a,b,c,e$. Count the matching with weight $1/N_{\rm pm}$ if no $W^{\le d}$-link edge between positions with mark at most $u^\star$ contains a position outside $\{a,b,c,e\}$. In that case every link edge of the prefix of marks below $u^\star$ lies inside $\{a,b,c,e\}$ and misses the position of mark $u^\star$, so it lies within three positions; hence $u^\star$ is the first time at which the prefix contains two disjoint link edges, and $\{a,b,c,e\}$ is the set of positions incident to link edges of the prefix at that time. The four positions are therefore determined by the realization: if matchings on $S_1$ and $S_2$ both satisfy the condition, with maximal marks $u_1\le u_2$, then the two edges of the first matching lie in the prefix at $u_2$, hence inside $S_2$, and they cover $S_1$, so $S_1=S_2$. The rule depends only on the set and its maximal mark, so the $N_{\rm pm}$ matchings on it receive total weight one, and the total weight of all matchings is at most one. A positive weight implies two disjoint link edges. (The enumeration in Appendix~\ref{app:verify} is a sanity check of this rule on all graphs with six ordered vertices.)

\emph{Insertion.} Each matching corresponds to eight ordered tuples $(a,b,c,e)$. The marks are independent of the counts and feasibility depends only on the labels, so averaging over the marks gives a function of the counts, to which \eqref{eq:iterated} applies. Insert the four positions together with independent marks; since $z^4p^2=t^4$, the expected total weight is $t^4/8$ times the $\nu'$-average of the conditional probability of the counting event. Given the labels and $u^\star$, the following event suffices:
\begin{itemize}
\item no two positions of the list complete any of $a,b,c,e$, and no position of the list completes any of the six pairs among $a,b,c,e$;
\item no two positions of the list with marks at most $u^\star$ complete $r_0$, and no position with mark at most $u^\star$ completes one of the four pairs containing $r_0$.
\end{itemize}
The first item gives feasibility of the enlarged list; the second, stated with $W$ in place of $W^{\le d}$, implies the stopping condition. By splitting, the counts with marks at most $u^\star$ and above $u^\star$ are independent Poisson vectors with means $u^\star zx$ and $(1-u^\star)zx$, so the split counts again have a product Poisson law, and feasibility is decreasing in both. Lemma~\ref{lem:void}, applied to the prefix with the density $u=u^\star z$ (means $u^\star zx_a$), and Lemma~\ref{lem:harris} give conditional probability at least
\[
 \exp\Big(-\frac{(4+(u^\star)^2)t^2}2-t\big(\Xi_o+u^\star\Xi_v\big)\Big).
\]
The maximum of four independent uniform marks has $\E u^\star=4/5$ and $\E(u^\star)^2=2/3$, and it is independent of the labels. Averaging over the marks and over $\nu'/M$, Jensen's inequality and the bounds on $\int\Xi_o\,\dd\nu'$, $\int\Xi_v\,\dd\nu'$ give the exponent $-\frac73t^2-\frac tM(6+\frac{16}5)\lambda_d$, and $6+16/5=\kappa$.
\end{proof}

\section{Triples: a second difference that detects the residual}\label{sec:dual}

\paragraph{Detecting the residual.} Two feasible lists of the same size may accept a fresh root with very different probabilities. The residual $\Vres$ in \eqref{eq:flow} is the part of $U$ not explained by an affine function of $N$, and \eqref{eq:integral} discards it. Since
\[
 \Vres=\E\Var(U\mid N)+\min_{\alpha,\xi}\E\big[(\E[U\mid N]-\alpha-\xi N)^2\big],
\]
it contains both the variation of $U$ among lists of the same size and any nonlinear dependence of $\E[U\mid N]$ on $N$. A statistic $S$ with $\E S=\E[NS]=0$ detects it. Indeed $\E[(U-\alpha-\xi N)S]=\E[US]$ for all real $\alpha,\xi$, so the Cauchy--Schwarz inequality gives
\[
 \Vres\ \ge\ \frac{(\E[US])^2}{\E[S^2]}\qquad\text{whenever }\E[S^2]>0 .
\]
Second differences annihilate affine functions of $N$, so we take for $S$ the adjoint of a second-order insertion operator (Lemma~\ref{lem:adjoint}). Corollary~\ref{cor:trade} uses the equivalent quadratic form of this bound, which keeps a free parameter $\eta$ for balancing the residual against the repair deficit.

Let
\[
 f(a,b)=\min\{k(a,b),\tau\},\qquad \lambda=\E^*f(a,b),
\]
and for a Palm edge write $f_i=\min\{k_i,\tau\}$, $Y=\sum_if_i$, so $\lambda=\E^*Y/3$. Put
\[
 V_f=\sum_if_i^2-\frac{Y^2}3,\quad
 Q_2=\E^*\Big[\frac{Y^2}9-\frac{V_f}6\Big]=\frac13\E^*\sum_{i<j}f_if_j,\quad
 \delta=\sum_i\Big(f_i-\frac{f_i^2}{k_i}\Big),\quad
 H=\sum_if_i(\sigma-k_i),
\]
with $0/0=0$. Note that $\sum_if_i^3/k_i=\sum_if_i^2-\tau\delta$ and $\sum_if_i^2/k_i=Y-\delta$. Let $t_\eta=0.61646$. For $0<t\le t_\eta$ put $u_t=t(1-t^2/2)$ and
\[
 v_t=\sum_{j=1}^4\frac{(-\tau)^{j-1}u_t^j}{j!},
\]
and put $v_t=0$ for $t>t_\eta$. Define
\[
 \Theta_t=\tfrac13\E^*\Big[(1+2t^2)\delta+v_t\Big(\sum_if_i^2-\tau\delta\Big)\Big].
\]

For a feasible list $n$ write $G_a,G_{ab},G_{abc},\ldots$ for the indicators that the indicated new labels can be inserted into $n$ simultaneously. On $G_{ab}=1$ define the second difference
\[
 \partial_{ab}F(n)=F(n+a+b)-F(n+a)-F(n+b)+F(n),
\]
and set $G_{ab}\partial_{ab}F=0$ when $G_{ab}=0$.

\begin{lemma}[Adjoint of pair insertion]\label{lem:adjoint}
Let
\[
 S(n)=\sum_{i\ne j}f(y_i,y_j)-2z\sum_i\int f(y_i,c)G_c\,\dd c+z^2\iint f(c,e)G_{ce}\,\dd c\,\dd e,
\]
where the sums are over positions of $n$ and $y_i$ is the label of position $i$. For every function $F$ of feasible lists,
\begin{equation}\label{eq:ibp}
 \E_{\mu_t}[SF]=z^2\iint f(a,b)\,\E_{\mu_t}\big[G_{ab}\,\partial_{ab}F\big]\,\dd a\,\dd b .
\end{equation}
In particular $\E S=\E[NS]=0$. Moreover
\begin{align}
 \E[S^2]&\le2z^2h\Big[\Big(1+\frac{7t^2}2\Big)\lambda+2tQ_2+t^3-\Theta_t\Big],\label{eq:norm}\\
 -\E[SU]&\ge t^2e^{-3t^2/2}\,\E^*\big[Ye^{-t\sigma}\big]/3-4\tau\Delta .\label{eq:corr}
\end{align}
\end{lemma}

\begin{proof}
\emph{The identity.} Apply \eqref{eq:iterated} with $j=2$ to the first sum of $S$ and with $j=1$ to the second, using $G_a(n)G_c(n+a)=G_{ac}(n)$. This gives
\begin{multline*}
 \E[SF]=z^2\iint f(a,b)\E\big[G_{ab}F(n+a+b)\big]\\
 -2z^2\iint f(a,c)\E\big[G_{ac}F(n+a)\big]
 +z^2\iint f(c,e)\E\big[G_{ce}F(n)\big],
\end{multline*}
and by the symmetry of $f$ the middle term equals $-z^2\iint f(a,b)\E[G_{ab}(F(n+a)+F(n+b))]$. If $F$ is affine in $N$, then $\partial_{ab}F=0$.

\emph{The second moment.} Apply \eqref{eq:ibp} with $F=S$ and bound $\partial_{ab}S$ on $G_{ab}=1$ from above term by term; negative contributions are dropped since $f\ge0$. We use
\[
 \int f(a,b)\,\dd b\le h,\qquad \iint f^2=h\big(\lambda-\E^*\delta/3\big),\qquad \iint fK=h^2\lambda,\qquad\int K(a,b)\,\dd b=h^2 .
\]

(i) The pair sum. Here $\partial_{ab}$ of the first sum is $2f(a,b)$, contributing $2z^2\iint f^2Z_{ab}$. By \eqref{eq:Zab}, $w_0\ge1-t^2/2$, concavity of $x\mapsto1-e^{-u_tx}$ on $[0,\tau]$ and the alternating Taylor bound $(1-e^{-u_t\tau})/\tau\ge v_t$, we have $Z_{ab}\le1-v_tf(a,b)$ for $t\le t_\eta$, and trivially for $t>t_\eta$. Hence this part is at most $2z^2h\,\E^*[(f^2/k)(1-v_tf)]$, where $f,k$ refer to the pair $(a,b)$, and by exchangeability this equals $2z^2h[\lambda-\frac13\E^*\delta-\frac{v_t}3\E^*(\sum_if_i^2-\tau\delta)]$.

(ii) New positions in the single sum. The terms of the second sum indexed by the new position $a$ contribute $2z\int f(a,c)(G_{ac}-G_{abc})\,\dd c$. On $G_{ab}=1$ the difference of indicators is at most $W(a,b,c)+\sum_{i\in n}W(b,c,y_i)$. Together with the terms for $b$, and by the one-point insertion bound $\E\sum_iW(b,c,y_i)\le zK(b,c)$, this part contributes at most
\[
 4z^3\iiint f(a,b)f(a,c)\big[W(a,b,c)+zK(b,c)\big]\le4z^3\Big(h^2Q_2+zh^3\big(\lambda-\E^*\delta/3\big)\Big).
\]
For the first term $\iiint f(a,b)f(a,c)W(a,b,c)=p\,\E^*[f(a,b)f(a,c)]=h^2Q_2$ by exchangeability. For the second use $2xy\le x^2+y^2$ and $\int K(b,c)\,\dd c=p$.

(iii) Old positions in the single sum. For an old position $i$ the second difference of the indicator is $G_{ac}+G_{bc}-G_{abc}-G_c$. It is positive only if $G_{ac}=G_{bc}=1$ and $G_{abc}=0$, and on $G_{ab}=1$ this forces $W(a,b,c)=1$. So this part contributes at most
\[
 2z^4\iiiint f(a,b)f(y,c)W(a,b,c)\,\dd y\,\dd a\,\dd b\,\dd c\le2z^4h^3\lambda .
\]

(iv) The last term of $S$. Since $G_{abce}\le G_{bce}$, the second difference of $G_{ce}$ is at most $G_{ce}-G_{ace}$, and on $G_{ab}=1$ this is at most $W(a,c,e)+\sum_{i\in n}[W(a,c,y_i)+W(a,e,y_i)]$. This part contributes at most
\[
 z^4\int f(a,b)f(c,e)\big[W(a,c,e)+zK(a,c)+zK(a,e)\big]\le z^4\big(h^3\lambda+2zh^4\big).
\]
Adding (i)--(iv), dividing by $2z^2h$ and using $zh=t$ gives \eqref{eq:norm}.

\emph{The correlation.} By \eqref{eq:iterated}, the identity \eqref{eq:ibp} for $F=U$ can be read backwards: $\E[SU]$ is the expectation of $\sum_{i\ne j}f(y_i,y_j)\big(U(n)-U(n-i)-U(n-j)+U(n-i-j)\big)$. Expose a fresh root and replace $U$ by the indicator that the root is insertable. If the root is insertable all four terms equal one. Otherwise the bracket equals $-1$ exactly when both $i$ and $j$ are repairs, that is, when the link is the single edge $\{i,j\}$, and equals $+1$ exactly when $\{i,j\}$ is an inclusion-minimal vertex cover of the link of size two.

If the link is a single edge it has no minimal two-point cover. If there is exactly one repair the link is a star with at least two leaves, and its only possible minimal two-point cover is the set of two leaves. If the root fails and there is no repair, there are at most four minimal two-point covers: one point lies in a fixed edge, and the other lies in an edge avoiding the first point. Thus, counting both orders and using $f\le\tau$, the positive part is at most $2\tau(2\,\1_{\rm fail}-\#\text{repairs})\times2$ in every case, with expectation at most $4\tau\Delta$.

For the negative part, a link consisting of a single edge contributes through both orderings of that edge, and \eqref{eq:iterated} for ordered pairs counts each ordering once. So prescribe an ordering $(a,b)$ of the unique link edge, with $W(r_0,a,b)=1$, and require that no two positions of the list complete $a$, $b$ or $r_0$, and that no position of the list completes $ab$, $ar_0$ or $br_0$. Then $a,b$ are jointly insertable and the link of $r_0$ is exactly $\{a,b\}$. By Lemma~\ref{lem:void} this event has probability at least $e^{-3t^2/2-t\sigma}$, and \eqref{eq:iterated} with $z^2p=t^2$ and exchangeability bound the negative part below by $t^2e^{-3t^2/2}\E^*[f(a,b)e^{-t\sigma}]=t^2e^{-3t^2/2}\E^*[Ye^{-t\sigma}]/3$.
\end{proof}

The bound \eqref{eq:corr} is not used below: Corollary~\ref{cor:trade} repeats its case analysis pointwise and obtains a sharper estimate.

\begin{corollary}[Trading repairs against the residual]\label{cor:trade}
For $0\le12\tau\eta\le1$,
\begin{align*}
 \Delta+z\Vres\ \ge\ &2(1-8\tau\eta)D(t)+2\eta t^2e^{-3t^2/2}\,\E^*\big[(Y+tH)e^{-t\sigma}\big]/3\\
 &-2\eta^2t\Big[\Big(1+\frac{7t^2}2\Big)\lambda+2tQ_2+t^3-\Theta_t\Big].
\end{align*}
\end{corollary}

\begin{proof}
\emph{The residual.} For every affine $\phi$, orthogonality of $S$ to affine functions of $N$ gives
\[
 0\le\E\big[(U-\phi(N)+\eta S/z)^2\big]=\E(U-\phi(N))^2+\frac{2\eta}z\E[SU]+\frac{\eta^2}{z^2}\E[S^2].
\]
Minimizing over $\phi$ gives $z\Vres\ge-2\eta\E[SU]-\eta^2\E[S^2]/z$.

\emph{A pointwise inequality.} For a realized list and root, let $d'=2\,\1_{\rm fail}-\#\text{repairs}$, so $\E d'=\Delta$. Let $P'$ be the signed sum over ordered pairs of positions of $f$ times the backward second difference above, so $\E P'=\E[SU]$. Let $F'$ be the sum of $f$ over ordered link edges if at most three positions are incident to link edges, and $F'=0$ otherwise. We claim
\begin{equation}\label{eq:pointwise}
 d'-2\eta P'\ \ge\ 2(1-8\tau\eta)\1\{\text{two disjoint link edges}\}+2\eta F' .
\end{equation}
The cases are as follows.
\begin{center}
\begin{tabular}{lccc}
\toprule
link & $d'$ & $P'\le$ & $F'\le$\\
\midrule
empty & $0$ & $0$ & $0$\\
single edge $\{i,j\}$ & $0$ & $-2f(y_i,y_j)$ & $2f(y_i,y_j)$\\
two adjacent edges & $1$ & $2\tau$ & $4\tau$\\
triangle & $2$ & $6\tau$ & $6\tau$\\
two disjoint edges or more & $2$ & $8\tau$ & $0$\\
star with at least three leaves & $1$ & $0$ & $0$\\
\bottomrule
\end{tabular}
\end{center}
For a single edge both sides equal $4\eta f$. For two adjacent edges the left side is at least $1-4\tau\eta$ and the right side at most $8\tau\eta$; for a triangle these are $2-12\tau\eta$ and $12\tau\eta$; both comparisons hold for $12\tau\eta\le1$. For a matching the left side is at least $2-16\tau\eta$. Every other link without two disjoint edges is a star with at least three leaves and contributes nonnegatively. (The enumeration in Appendix~\ref{app:verify} checks \eqref{eq:pointwise} on every graph on six ordered positions.)

\emph{The term $F'$.} Insert an ordered pair $(a,b)$ with $W(a,b,r_0)=1$. Require that no two positions of the list complete $a$, $b$ or $r_0$, that no position completes $ab$, and that at most one position has a label in the union of the completion sets of $ar_0$ and $br_0$ outside the completion set of $ab$. This implies joint insertability and that at most three positions are incident to link edges. The last count has mean at most $x'=t(k(a,r_0)+k(b,r_0))$ under the product law, and $(1+x)e^{-x}$ decreases on $x\ge0$; by Lemma~\ref{lem:void} and Lemma~\ref{lem:harris} the event has probability at least $e^{-3t^2/2-t\sigma}(1+x')$. By \eqref{eq:iterated} and exchangeability, $\E F'\ge t^2e^{-3t^2/2}\E^*[(Y+tH)e^{-t\sigma}]/3$.

Taking expectations in \eqref{eq:pointwise}, and using the residual bound with \eqref{eq:norm}, proves the corollary.
\end{proof}

\section{Triples: completion of the estimate}\label{sec:completion}

\subsection{Combining the three estimates}
We now combine the initial estimate \eqref{eq:initial}, the matching estimate \eqref{eq:matching} and the residual estimate of Corollary~\ref{cor:trade}. The matching estimate counts only edges whose pair codegrees lie below a cutoff, and different cutoffs suit different ranges of codegrees, so we average it over four cutoffs. The goal is the uniform inequality
\[
 1-\frac2{A^2p}\ \ge\ 0.04248
\]
for every regular triple pattern. The argument below reduces it to a finite family of inequalities in one real variable, verified in exact rational arithmetic. All parameters are fixed rational numbers. They were found by numerical search, and the proof does not depend on how they were found. Four cutoffs suffice for the stated bound, and we make no claim that this choice is optimal. The function $g$ below sets the weight $\eta$ of the residual in Corollary~\ref{cor:trade}; the $d_i$ are the cutoffs and the $\pi_i$ their weights; the $\rho_i$ are tangent points in \eqref{eq:tangent}, and the $y_i$ are tangent points for $(1-\beta)^2$ in \cref{sec:onedim}.

Let $c_g=0.76787$, $g(t)=c_g(t_\eta-t)_+$, $\eta=tg(t)$ and $\omega(t)=1-8\tau\eta$. Since $3c_g\tau t_\eta^2\le1$ we have $12\tau\eta\le1$ for all $t$, so Corollary~\ref{cor:trade} applies and $\omega\ge1/3$. We mix the matching estimate \eqref{eq:matching} at four cutoffs $d_i$ with probabilities $\pi_i$, and we use supporting lines with parameters $\rho_i$ and $y_i$. The following decimals are exact.
\begin{center}
\begin{tabular}{crrrr}
\toprule
$i$ & $d_i$ & $\rho_i$ & $y_i$ & $\pi_i$\\
\midrule
1 & 0.28346 & 0.07917 & 0.35931 & 0.10092\\
2 & 0.47499 & 0.17547 & 0.51740 & 0.11642\\
3 & 0.65957 & 0.24432 & 0.66524 & 0.34190\\
4 & 0.75104 & 0.29380 & 0.79277 & 0.44076\\
\bottomrule
\end{tabular}
\end{center}
Note $d_4=\tau$ and $\sum_i\pi_i=1$. Write $M_i=M(d_i)$, $\lambda_i=\lambda_{d_i}$, $c_i=\kappa\rho_i$ and $\Upsilon_i(t)=7t^2/3+c_it$. Since $\lambda\mapsto Me^{-\kappa t\lambda/M}$ is convex, its tangent at $\lambda=\rho_iM$ gives
\begin{equation}\label{eq:tangent}
 M_ie^{-\kappa t\lambda_i/M_i}\ \ge\ e^{-c_it}\big[(1+c_it)M_i-\kappa t\lambda_i\big],
\end{equation}
which also holds for $M_i=0$. Define
\begin{align*}
 (I_i,J_i)&=\int_s^\infty\omega(t)e^{-\Upsilon_i(t)}\Big(\frac t2(1+c_it),\ \frac\kappa2t^2\Big)\,\dd t,\\
 \big(\Gamma_0(u),\,D_0(u),\,P_0\big)&=4\int_s^{t_\eta}\Big(ge^{-3t^2/2-tu},\ g^2\Big(1+\frac{2ut}3+\frac{7t^2}2\Big),\ g^2t^3\Big)\,\dd t,\\
 \big(\Gamma_1(u),\,D_a,\,V_0\big)&=4\int_s^{t_\eta}\big(tge^{-3t^2/2-tu},\ g^2(1+2t^2),\ g^2v_t\big)\,\dd t,
\end{align*}
$D_1=D_0'(u)$ (a constant), $R_f=V_0+\frac32D_1$, and
\[
 \Phi=B(\sigma)+Y\big(\Gamma_0(\sigma)-D_0(Y)\big)+\Gamma_1(\sigma)H+(D_a-\tau V_0)\delta+\frac{V_0Y^2}3+R_fV_f .
\]

\begin{lemma}\label{lem:assembled}
For every regular triple pattern,
\[
 1-\frac2{A^2p}\ \ge\ -C-P_0+\sum_i\pi_i\big(I_iM_i-J_i\lambda_i\big)+\frac13\E^*\Phi .
\]
\end{lemma}

\begin{proof}
By \eqref{eq:flow}, $1-R(\infty)=1-R(s)+2\int_s^\infty t^{-3}\frac{w-u}{w^3}(\Delta+z\Vres)\,\dd t$. The bracket is nonnegative and $w-u\ge w^3$, so we may replace $(w-u)/w^3$ by one before applying Corollary~\ref{cor:trade}. Use \eqref{eq:initial} for $1-R(s)$. Since $\omega\ge0$, for the term $2\omega D$ we may use the mixture $D\ge\sum_i\pi_i\cdot\text{(right side of \eqref{eq:matching} at }d_i)$ and \eqref{eq:tangent}; with the factor $2t^{-3}\cdot2\cdot t^4/8$ this gives $\sum_i\pi_i(I_iM_i-J_i\lambda_i)$. For the remaining terms of Corollary~\ref{cor:trade}, $\eta=tg$, $2t^{-3}\cdot2t^2\eta=4g$ and $2t^{-3}\cdot2\eta^2t=4g^2$; the factor $4$ is part of the definitions of $\Gamma_0,\Gamma_1,D_0,D_a,V_0,P_0$. The term with $(Y+tH)$ gives $(Y\Gamma_0(\sigma)+H\Gamma_1(\sigma))/3$ inside the Palm expectation. The term with $t^3$ gives $-P_0$. Using $\lambda=\E^*Y/3$ and $2t\cdot Q_2=\E^*[\frac{2t}9Y^2-\frac t3V_f]$, the terms with $\lambda$ and $Q_2$ give $-\E^*[YD_0(Y)]/3+\E^*[\frac32D_1V_f]/3$. The term with $\Theta_t$ gives $\E^*[D_a\delta+V_0(\sum_if_i^2-\tau\delta)]/3$, and $\sum_if_i^2=V_f+Y^2/3$.
\end{proof}

\subsection{Reduction to a one-dimensional inequality}\label{sec:onedim}
Let $\underline I_i>0$ and $\overline J_i$ be certified lower and upper bounds for $I_i$ and $J_i$ (see \cref{sec:certificate}). Lemma~\ref{lem:M} and $(1-\beta)^2\ge2y(1-\beta)-y^2$ give
\[
 M_i\ge2y_i\PP^*(m\le d_i)-y_i^2-5d_i\lambda_i,\qquad \lambda_i=\tfrac13\E^*\big[\sigma\1\{m\le d_i\}\big].
\]
Since $M_i\ge0$, $\underline I_i>0$ and $\lambda_i\ge0$, we have $I_iM_i-J_i\lambda_i\ge\underline I_iM_i-\overline J_i\lambda_i$, and the lower bound for $M_i$ may be inserted. Put $\mathcal C_0=-C-P_0-\sum_i\pi_i\underline I_iy_i^2$. By Lemma~\ref{lem:assembled}, $1-2/(A^2p)$ is at least the Palm expectation of
\begin{equation}\label{eq:score}
 \mathcal C_0+\frac\Phi3+\sum_{i:\,m\le d_i}\pi_i\Big[2\underline I_iy_i-\big(5d_i\underline I_i+\overline J_i\big)\frac\sigma3\Big].
\end{equation}
This is a function of the three codegrees $(k_1,k_2,k_3)$ of a single edge. It therefore suffices to show that \eqref{eq:score} is at least $\varepsilon_3=0.04248$ for every $(k_1,k_2,k_3)\in[0,\infty)^3$, because then $A^2p\ge2/(1-\varepsilon_3)$, and Lemma~\ref{lem:reduction} gives
\[
 t_*(3)\ \ge\ \frac{2}{6(1-\varepsilon_3)}=\frac{12500}{35907}.
\]
On each interval $\sigma\in[\sigma^-,\sigma^+]$ we replace $B(\sigma)$ by $B(\sigma^-)$ and $\Gamma_0(\sigma),\Gamma_1(\sigma)$ by nonnegative lower bounds $\underline\Gamma_0,\underline\Gamma_1$ valid at $\sigma^+$. This uses monotonicity of the integrals and $H\ge0$.

\emph{Maxima at most the cap.} Let $d_0=0$ and suppose $d_{j-1}<m\le d_j=:d$ (include $m=0$ for $j=1$). Then $f_i=k_i$, $Y=\sigma\in[d_{j-1},3d]$, $\delta=0$, and the sum in \eqref{eq:score} runs over $i\ge j$. Split $[d_{j-1},3d]$ at $d$ and $2d$. With $\Sigma_2=\sum_ik_i^2$ we have $H=\sigma^2-\Sigma_2$ and $V_f=\Sigma_2-\sigma^2/3$, so the coefficient of $\Sigma_2$ in $\Phi$ is $R_f-\underline\Gamma_1$. If it is nonnegative use $\Sigma_2\ge\sigma^2/3$; otherwise use $\Sigma_2\le nd^2+(\sigma-nd)^2$ for $\sigma\in[nd,(n+1)d]$, obtained by moving mass from the smaller to the larger of two interior coordinates until one reaches $0$ or $d$. The result is a quadratic $P$ in $\sigma$, and on $[\sigma^-,\sigma^+]$ its minimum is at least the smallest of its Bernstein coefficients
\[
 P(\sigma^-),\quad P(\sigma^+),\quad 2P\big(\tfrac{\sigma^-+\sigma^+}2\big)-\tfrac12\big(P(\sigma^-)+P(\sigma^+)\big).
\]

\emph{Maxima above the cap.} If $m>\tau$ the sum in \eqref{eq:score} vanishes, one capped value equals $\tau$, and $\tau\le Y\le y^+:=\min\{\sigma^+,3\tau\}$. Moreover
\[
 H\ge\sigma^-(Y-\tau),\qquad V_f\ge\frac{(3\tau-Y)^2}6,\qquad
 \delta\ge\frac{\tau(\sigma-Y)}{\tau+\sigma-Y}\ge\frac{\tau(\sigma^--Y)}{\tau+\sigma^--Y}.
\]
Indeed $\sum_if_ik_i\le\tau\sigma$; the variance of three numbers in $[0,\tau]$ with one equal to $\tau$ is minimized when the other two are equal; and $\delta=\sum_i(k_i-\tau)\tau/k_i$ over capped coordinates, so $\delta\ge\tau x/(\tau+x)$ with $x=\sigma-Y$, by subadditivity of the concave function $x\mapsto\tau x/(\tau+x)$. The last comparison is used only when $y^+-\sigma^-<\tau$, subdividing otherwise; its right side may be negative but remains a lower bound. The bounds for $V_f$ and $H$ enter with the nonnegative coefficients $R_f$ and $\underline\Gamma_1$. Since $0<V_0\le\frac32D_1$ and $D_a>\tau V_0$, the resulting expression is concave in $Y$, and it suffices to check $Y=\tau$ and $Y=y^+$. For $\sigma\ge45$ we use only $\Phi\ge B(45)-3\tau D_0(3\tau)$, which follows from $\Gamma_0,\Gamma_1,H,\delta,V_f\ge0$, $D_a>\tau V_0$ and $Y\le3\tau$.

\subsection{Certification of the bound}\label{sec:certificate}
The integrals of Lemma~\ref{lem:assembled} contain the exponential only through $e^{-\Upsilon_i}$, $e^{-3t^2/2-tu}$ and $B$. Replacing each exponential by a truncated Taylor polynomial of suitable degree, and bounding the tails beyond $t_{\max}=5/2$ explicitly, gives rational lower bounds $\underline I_i,\underline\Gamma_0,\underline\Gamma_1$ for $I_i,\Gamma_0,\Gamma_1$ and a rational lower bound for $B$, together with rational upper bounds $\overline J_i$ for $J_i$; every direction follows from Taylor's theorem with remainder, and Appendix~\ref{app:certificate} lists the degrees and the tail bound. The remaining integrals are integrals of polynomials with rational coefficients and are computed exactly. Starting from the twelve intervals of the region $m\le\tau$ and from $[\tau,45]$, the program \texttt{star\_cert.py} (Appendix~\ref{app:verify}) bisects until the lower bound on each interval exceeds $0.04248$. It terminates with $17,30,30,13$ intervals for the four rows and $31$ above the cap, with maximum depth $17$, and checks the region $\sigma\ge45$ separately. This proves \cref{thm:main} for triples with $\varepsilon_3=0.04248$; \cref{sec:sharper} improves the constant to $3/40$. \qed

\paragraph{Why a different estimate is needed.} No fixed admissible choice of the parameters in Lemma~\ref{lem:assembled} can certify the uniform bound $0.4$. For such a choice, the right side of the lemma has limit superior at most $3/28$ in the dilute limit (Remark~\ref{rem:triples}). Since the bound must hold for all regular patterns, the uniform loss it certifies is at most $3/28$. This puts a ceiling of $28/75<0.3734$ on the bound for $t_*(3)$ obtainable from the lemma; $28/75$ is not a proved lower bound. The refinement of \cref{sec:sharper} has the same ceiling. The value $0.4$ requires a loss of $1/6$, and dilute patterns do satisfy this (Corollary~\ref{cor:dilute}). The shortfall therefore lies in the estimates of \cref{sec:triples,sec:dual}, and \cref{sec:conditional} develops a different analysis of the insertion probability.

\section{Triples: thinned matchings, stars and wedges}\label{sec:sharper}

The estimate of \cref{sec:completion} discards every edge with a pair codegree above the cutoff, credits only links that contain two disjoint edges or have at most three positions, and pays all codegree costs of a matching through one application of Jensen's inequality. This section removes these restrictions. The matching estimate is applied to a random thinning of the link of the root whose retention probability absorbs the known costs of each matching edge, stars with any number of leaves contribute through a partial credit, and links on three positions contribute through their wedges. Together with a simpler bound for the residual this gives the following improvement of \cref{sec:completion}.

\begin{theorem}\label{thm:sharper}
Every regular triple pattern satisfies $1-2/(A^2p)\ge3/40$. Consequently $A^2p\ge2/(1-\varepsilon_3)$ with $\varepsilon_3=3/40$, and
\[
 t_*(3)\ \ge\ \frac2{6(1-\varepsilon_3)}=\frac{40}{111}\ >\ 0.36036 .
\]
\end{theorem}

The proof uses the stopping rule and the insertion argument of Lemma~\ref{lem:matching}, the identity \eqref{eq:ibp} and the term-by-term proof of \eqref{eq:norm}, and the case analysis behind \eqref{eq:pointwise}. The final step is an interval computation in integer arithmetic (\cref{sec:sharper-cert}). This section is not part of the Lean formalization of Appendix~\ref{app:lean}.

\subsection{Normalization}
Write $\dd\mu=h^{-1}\dd x$ for free label integrals. Then $\iint W(v,a,b)\,\dd\mu(a)\,\dd\mu(b)=1$, $k(v,a)=\int W(v,a,b)\,\dd\mu(b)$ and $\int k(v,a)\,\dd\mu(a)=1$; a root has law $x=h\mu$, the oriented Palm law is $hW(v,a,b)\,\dd\mu^3$, and an insertion of $j$ ordered positions carries the factor $t^j$. On an oriented edge $(v,a,b)$ with root $v$ write
\[
 k=k(a,b),\qquad l_1=k(v,a),\qquad l_2=k(v,b),\qquad L=l_1+l_2,\qquad \sigma=k+L,\qquad l_{\max}=\max\{l_1,l_2\}.
\]
Every function of $(k,l_1,l_2)$ below is symmetric in $l_1,l_2$, and the Palm law of the three pair codegrees is exchangeable.

Fix $s=0.03$, $T_*=1.9$ and $w_0(t)=e^{-t^2/2}$. The functions $g,y,c,b_0,d,B,\tau$ of $t$ are nonnegative and constant on each of the $19$ intervals of Table~\ref{tab:sharper}. Put $\eta=tg$. The pair weight is
\[
 f(a,b)=f_t\big(k(a,b)\big),\qquad
 f_t(x)=\begin{cases}\min\{x,4/5\},&0\le x\le2,\\ \tau(t),&x>2,\end{cases}
\]
and $f_x=f_t(x)$ for a real number $x$. Since $4/5\le\tau\le1.48<2$, we have $0\le f_x\le\min\{x,\tau\}$. The table gives $12\tau\eta\le0.998$ and $2\eta c\le0.169$ on $[s,T_*]$. The identity \eqref{eq:ibp} holds for every symmetric $f\ge0$, and parts (ii)--(iv) of the proof of \eqref{eq:norm} use only $0\le f\le k$.

\begin{table}[t]
\centering
\small
\begin{tabular}{rrrrrrrr}
\toprule
$t\le$ & $g$ & $y$ & $c$ & $b_0$ & $d$ & $B$ & $\tau$\\
\midrule
0.10 & 0.521 & 0.877 & 1.017 & 0.889 & 0.363 & 3.300 & 1.480\\
0.15 & 0.456 & 0.860 & 1.022 & 0.680 & 0.350 & 3.349 & 1.140\\
0.20 & 0.398 & 0.835 & 1.018 & 0.525 & 0.326 & 3.402 & 1.040\\
0.25 & 0.336 & 0.805 & 1.002 & 0.480 & 0.297 & 3.454 & 0.990\\
0.30 & 0.280 & 0.780 & 0.981 & 0.467 & 0.280 & 3.500 & 0.980\\
0.35 & 0.228 & 0.748 & 0.945 & 0.464 & 0.246 & 3.541 & 1.000\\
0.40 & 0.182 & 0.730 & 0.932 & 0.464 & 0.237 & 3.581 & 1.000\\
0.45 & 0.143 & 0.712 & 0.922 & 0.465 & 0.227 & 3.618 & 1.000\\
0.50 & 0.111 & 0.697 & 0.920 & 0.463 & 0.221 & 3.646 & 1.000\\
0.55 & 0.086 & 0.680 & 0.911 & 0.448 & 0.209 & 3.664 & 1.000\\
0.60 & 0.066 & 0.666 & 0.910 & 0.428 & 0.204 & 3.678 & 1.000\\
0.65 & 0.051 & 0.653 & 0.910 & 0.398 & 0.200 & 3.692 & 1.000\\
0.70 & 0.039 & 0.635 & 0.900 & 0.351 & 0.188 & 3.710 & 1.000\\
0.80 & 0.026 & 0.618 & 0.902 & 0.288 & 0.183 & 3.726 & 1.000\\
0.95 & 0.013 & 0.593 & 0.916 & 0.190 & 0.178 & 3.726 & 1.000\\
1.10 & 0 & 0.560 & 0.927 & 0.096 & 0.168 & 3.716 & 1.000\\
1.30 & 0 & 0.530 & 0.947 & 0 & 0.161 & 3.709 & 1.000\\
1.55 & 0 & 0.505 & 0.967 & 0 & 0.151 & 3.708 & 1.000\\
1.90 & 0 & 0.496 & 0.986 & 0 & 0.136 & 3.710 & 1.000\\
\bottomrule
\end{tabular}
\caption{The parameters of \cref{sec:sharper} on the intervals $(t_{\rm prev},t]$, starting at $s=0.03$. All entries are exact decimals.}\label{tab:sharper}
\end{table}

By \eqref{eq:flow}, $(w-u)/w^3\ge1$ and $\Delta+z\Vres\ge0$,
\begin{equation}\label{eq:sharper-start}
 1-R(\infty)\ \ge\ 1-R(s)+\int_s^{T_*}\frac2{t^3}\big(\Delta+z\Vres\big)\,\dd t .
\end{equation}
By \eqref{eq:loss}, \eqref{eq:Zab} and $w\ge w_0$ (Lemma~\ref{lem:void}(1)), $R(s)\le\E^*e^{-sw_0(s)k}/w_0(s)^2$, so $1-R(s)\ge\E^*I(k)$ with $I(k)=1-\exp(s^2-sw_0(s)k)$.

\subsection{Local credits}
Let $S$, $d'$ and $P'$ be as in \cref{sec:dual}, with the present weight $f$. As in the proof of Corollary~\ref{cor:trade},
\[
 \Delta+z\Vres\ \ge\ \E\big[d'-2\eta P'\big]-\eta^2\E[S^2]/z .
\]
Let $F'$ be the sum of $f$ over ordered link edges if at most three positions are incident to link edges, $3/j$ times that sum if the link is a star with $j\ge3$ edges, and $F'=0$ otherwise. Write $d'-2\eta P'=J+2\eta F'$ with $J=d'-2\eta(P'+F')$. The term $2\eta F'$ is kept, and $J$ is bounded below by credits on disjoint events. A \emph{wedge} of a link is a center together with an unordered pair of leaves joined to it. Recall that on failure the backward second difference of a pair of positions is $-1$ if both are repairs, $+1$ if the pair is an inclusion-minimal two-point cover, and $0$ otherwise.
\begin{itemize}
\item For a single edge $d'=0$ and $P'=-F'$, so $J=0$. For a star with $j\ge3$ edges $d'=1$, $P'=0$ and $2\eta F'\le2\eta\cdot6\tau\le1$, so $J\ge0$.
\item If the link consists of two adjacent edges with center $a$ and leaves $b,c$, then $d'=1$, $P'=2f(b,c)$ and $F'=2f(a,b)+2f(a,c)$, so $J=1-4\eta\big(f(a,b)+f(a,c)+f(b,c)\big)$, and we credit $J$ to its only wedge. If the link is a triangle, then $J$ is twice the same expression, and we credit $2/3$ of the expression to each of its three wedges.
\item If the link contains two disjoint edges, then $d'=2$ and $F'=0$. Let $\mathcal M$ be any matching of the link on four positions, and let $C_{\mathcal M}$ and $X_{\mathcal M}$ be the sums of $f$ and of $k$ over its four cross pairs. Every inclusion-minimal two-point cover meets both edges of $\mathcal M$, hence is a cross pair, so $P'\le2C_{\mathcal M}$ and $J\ge2(1-2\eta C_{\mathcal M})\ge2(1-2\eta X_{\mathcal M})_+$, using $8\tau\eta<1$. The same holds for any subprobability mixture over the choice of $\mathcal M$.
\end{itemize}
For the empty link $J=0$. The cases are exhaustive, since a graph with an edge and without two disjoint edges is a star or a triangle, up to isolated vertices. The script \texttt{palm\_036\_checks.py} checks the combined inequality on all graphs on six positions (Appendix~\ref{app:verify}).

\subsection{Stars and the variance}
Insert an ordered pair of positions with labels $(a,b)$, $W(v,a,b)=1$, and name the endpoints so that $k(v,a)=l_{\max}$. Require that no two positions of the list complete $v$, $a$ or $b$ and that no position completes $ab$, and write $C_{ij}$ for the completion set of the pair $ij$. Let $X_1$ and $X_2$ be the numbers of positions with labels in $A_1=C_{va}\setminus(C_{vb}\cup C_{ab})$ and in $A_2=C_{vb}\setminus C_{ab}$. Under the product law they are independent Poisson variables with means at most $tl_{\max}$ and $t(L-l_{\max})$. Give the edge the weight $1$ if $X_1+X_2\le1$, the weight $3/(1+X_1)$ if $X_2=0$ and $X_1\ge2$, and $0$ otherwise. On the required event the link has at most three incident positions in the first case, and it is a star with $1+X_1$ edges and center $a$ in the second, so this weight is at most the coefficient of $f(a,b)$ in $F'$. The weight is nonincreasing in $(X_1,X_2)$, hence a decreasing function of the list, and its product-law expectation decreases in each Poisson mean, since Poisson laws are stochastically ordered in the mean. Applying Lemmas~\ref{lem:harris} and~\ref{lem:void} to the product of the weight with the indicator of the required event bounds its conditional expectation below by
\[
 e^{-3t^2/2-tk}\,e^{-tL}\Big[1+tL+3\sum_{j\ge2}\frac{(tl_{\max})^j}{(j+1)!}\Big].
\]
For $x\ge0$ the series equals $\frac{x^2}2\int_0^13(1-r)^2e^{rx}\,\dd r\ge\frac{x^2}2e^{x/4}$, by Jensen's inequality for the probability density $3(1-r)^2$, which has mean $1/4$. By \eqref{eq:iterated},
\[
 \E F'\ \ge\ t^2\,\E^*\Big[e^{-3t^2/2-t\sigma}f_k\Big(1+tL+\tfrac12(tl_{\max})^2e^{tl_{\max}/4}\Big)\Big].
\]
For $\E S^2$, the four parts (i)--(iv) of the proof of \eqref{eq:norm}, divided by $2z^2h$, are bounded by the Palm expectations of
\[
 \frac{f_k^2}k\,e^{-tw_0(t)k},\qquad t f_k(f_{l_1}+f_{l_2})+2t^2\frac{f_k^2}k,\qquad t^2f_k,\qquad \frac{t^2}2f_k+t^3 .
\]
Part (i) uses \eqref{eq:Zab} directly, without the Taylor step for $v_t$. Part (ii) uses $\iint f^2\,\dd a\,\dd b=h\E^*[f_k^2/k]$ and $2xy\le x^2+y^2$. Parts (iii) and (iv) use only $0\le f\le k$ and the row integral of $k$. With $\eta=tg$, multiplying by $2/t^3$ gives the Palm expectation of
\begin{equation}\label{eq:Dt}
\begin{aligned}
 D_t={}&4ge^{-3t^2/2-t\sigma}f_k\Big(1+tL+\tfrac12(tl_{\max})^2e^{tl_{\max}/4}\Big)\\
 &-4g^2\Big[\frac{f_k^2}k\big(e^{-tw_0(t)k}+2t^2\big)+\frac32t^2f_k+tf_k(f_{l_1}+f_{l_2})+t^3\Big],
\end{aligned}
\end{equation}
with $0/0=0$.

\subsection{Thinned matchings}
Fix $t$. Let $U(v,a,b)\in[0,1]$ be measurable and symmetric in $a,b$. Given the root and the list, keep each unordered pair of positions forming a link edge independently with probability $U$, using coins independent of the marks of Lemma~\ref{lem:matching}. Put
\[
 a_0=k+\tfrac45L,\qquad V=Ue^{-ta_0},\qquad F=WV,\qquad q_v(a)=\int F(v,a,b)\,\dd\mu(b),\qquad m_v=\int q_v\,\dd\mu ,
\]
and assume $V\le d/l_{\max}$. Since $V\le d/l_1$ and $V\le e^{-4tl_1/5}$, we have $q_v(a)\le\bar l_1=\min\{d,\,l_1e^{-4tl_1/5}\}$, and similarly with $\bar l_2$.

Apply the stopping rule of Lemma~\ref{lem:matching} to the retained link, with the prescribed pairs $ab$ and $ce$ drawn from $\dd\nu=hF(v,a,b)F(v,c,e)\,\dd\mu^5$. For the stopping event it suffices to exclude every original link edge in the prefix that touches a position outside $\{a,b,c,e\}$; then the four positions are determined, since an earlier counted matching would lie inside them. This is the second item in the proof of Lemma~\ref{lem:matching}, and it does not involve the coins, so the uniqueness argument applies to every realization of the coins. Before applying \eqref{eq:iterated}, average over the coins and the marks; the result is a function of the counts, as in Lemma~\ref{lem:matching}. Discard forbidden triples on the four inserted labels and weight by the conditional expectation of $1/N_{\rm pm}$ over the remaining coins, where $N_{\rm pm}$ is the number of perfect matchings of the retained link on the four positions; call the result $\nu'$. Exclude old pairs completing any of the four labels and old positions completing any of their six pairs, and in the prefix up to the maximal mark $u_*$ also old pairs completing $v$ and old positions completing a pair formed by $v$ and an inserted label. As in Lemma~\ref{lem:matching}, the probability is at least $\exp\big(-\frac{4+u_*^2}2t^2-t(\Xi_o+u_*\Xi_v)\big)$, where $\Xi_o$ is the sum of the six internal pair codegrees and $\Xi_v$ the sum of the four root pair codegrees. By $\E u_*=4/5$, $\E u_*^2=2/3$ and Jensen's inequality, its average over the marks is at least
\[
 e^{-7t^2/3}e^{-t(a_0+a_0')}e^{-tX},
\]
where $a_0'$ belongs to $ce$ and $X$ is the sum of the four cross pair codegrees. The factor $e^{-t(a_0+a_0')}$, which carries the codegree costs of the two matching edges, is absorbed into $V$, and $e^{-7t^2/3}$ stays outside. The matching credit is $2(1-2\eta X)_+$, and the overall factor is $(2/t^3)\cdot2\cdot t^4/8=t/2$, so the matching events contribute at least
\[
 \frac t2e^{-7t^2/3}\int(1-2\eta X)_+e^{-tX}\,\dd\nu'
\]
to the integrand of \eqref{eq:sharper-start}.

The mass of $\nu$ is $\int m_v^2\,\dd x(v)\ge2y\E^*V-y^2$. Each of the four triples among $a,b,c,e$ costs at most $d\,\E^*[Vk]$: integrate out $e$, use $q_v(c)\le d$ and integrate $W(a,b,c)$ in $c$. For the multiplicity, $1-1/N_{\rm pm}\le(N_{\rm pm}-1)/2$, and each of the two alternative matchings contains a specified original cross edge. By $2xy\le x^2+y^2$ its integral is
\[
 h\int q_v(a)q_v(c)W(v,a,c)\,\dd\mu^3\ \le\ h\int q_v(a)^2k(v,a)\,\dd\mu^2\ \le\ \tfrac12\E^*\big[V(\bar l_1l_1+\bar l_2l_2)\big],
\]
and the two half charges together cost at most this amount. In the same way each cross codegree has integral at most $h\int q_v(a)q_v(c)k(a,c)\,\dd\mu^3\le h\int q_v(a)^2\,\dd\mu^2\le\frac12\E^*[V(\bar l_1+\bar l_2)]$. Hence
\[
 \nu'(1)\ \ge\ -y^2+\E^*\Big[V\Big(2y-4dk-\frac{\bar l_1l_1+\bar l_2l_2}2\Big)\Big],\qquad
 \int X\,\dd\nu'\ \le\ 2\E^*\big[V(\bar l_1+\bar l_2)\big].
\]
The function $X\mapsto(1-2\eta X)_+e^{-tX}$ is convex on $[0,\infty)$. For $\eta=0$ it is $e^{-tX}$. For $\eta>0$, on $[0,1/(2\eta)]$ its second derivative is $te^{-tX}(4\eta+t-2\eta tX)>0$, and at $X=1/(2\eta)$ its slope jumps from a negative value to $0$. Since $2\eta c<1$, its tangent at $X=c$ is $e^{-ct}(\alpha-\beta X)$ with
\[
 \alpha=1+ct-2g(tc)^2,\qquad \beta=t(1+2g-2tgc),
\]
both nonnegative since $2\eta c<1$. Put
\[
 Z=\alpha\Big(2y-4dk-\frac{\bar l_1l_1+\bar l_2l_2}2\Big)-2\beta(\bar l_1+\bar l_2).
\]
The resulting bound holds for every admissible $U$, so at each $t$ we may take $V=\min\{e^{-ta_0},d/l_{\max}\}$ where $Z>0$ and $V=0$ elsewhere, which is $U=Ve^{ta_0}\in[0,1]$. This gives the Palm expectation of
\begin{equation}\label{eq:Mt}
 M_t=\frac t2e^{-7t^2/3-ct}\Big\{\min\Big\{e^{-ta_0},\frac d{l_{\max}}\Big\}[Z]_+-\alpha y^2\Big\}.
\end{equation}

\subsection{Wedges}
Now let the distinguished pair be the root and the center, $(v,a)$, and let $b,c$ be the labels of the two leaves. In this subsection $k=k(v,a)$, $l_b=k(v,b)$, $m_b=k(a,b)$ and $L_b=l_b+m_b$; the Palm law of $(k,l_b,m_b)$ is that of $(k,l_1,l_2)$. Put $H_0=1-4\tau\eta>0$ and $\gamma_b=1-8\eta\max\{f_{l_b},f_{m_b}\}/H_0\in[0,1]$. Since $f(b,c)\le\tau$, $f(a,b)\le\max\{f_{l_b},f_{m_b}\}$ and $(\gamma_b+\gamma_c)/2\ge\gamma_b\gamma_c$,
\[
 1-4\eta\big(f(a,b)+f(a,c)+f(b,c)\big)\ \ge\ H_0\gamma_b\gamma_c .
\]
Let $\phi$ be the piecewise linear function with the values of Table~\ref{tab:phi} at its knots and $\phi=0$ on $[4,\infty)$, put $Y=b_0\phi(k)$, and
\[
 u_b=\gamma_be^{-tL_b}\1\{2kY>2L_b/3\},\qquad W_b=W(v,a,b),\qquad
 \dd\xi=hW_bu_bW_cu_c\,\dd\mu(v)\,\dd\mu(a)\,\dd\mu(b)\,\dd\mu(c).
\]
Then $u_b\in[0,1]$ is symmetric under $v\leftrightarrow a$.

\begin{table}[t]
\centering
\small
\begin{tabular}{r*{14}{r}}
\toprule
$k$ & 0 & 0.1 & 0.2 & 0.3 & 0.4 & 0.5 & 0.6 & 0.7 & 0.8 & 1 & 1.5 & 2 & 3 & 4\\
$\phi(k)$ & 0 & 0 & 0.029 & 0.642 & 0.988 & 1 & 0.803 & 0.572 & 0.483 & 0.738 & 0.681 & 0.549 & 0.275 & 0\\
\bottomrule
\end{tabular}
\caption{The knots of the wedge profile $\phi$.}\label{tab:phi}
\end{table}

Weight $\xi$ by $D_{bc}=(1-W(a,b,c))(1-W(v,b,c)/3)$. The first factor ensures that the three new positions are jointly feasible, and the second accounts for the triangle credit. Insert the three positions and require that no two old positions complete any of $v,a,b,c$ and that no old position completes any of their six pairs. These decreasing events have probability at least $e^{-2t^2-t(k+L_b+L_c+k(b,c))}$ by Lemmas~\ref{lem:harris} and~\ref{lem:void}, and on them the full link of $v$ is a wedge with center $a$, or a triangle when $W(v,b,c)=1$. The ordered insertion and the two leaf orders give the factor $t^3/2$, which cancels $2/t^3$. Each wedge receives at most the credit assigned to it in the local credits, and links on three positions are disjoint from the matching events and from the stars with at least three edges of the previous subsections. The wedges therefore contribute at least
\[
 H_0e^{-2t^2}\int e^{-tk-tk(b,c)}D_{bc}\,\dd\xi .
\]
Put $\delta(x)=(e^{-tB}-e^{-tx})_+$, so $e^{-tk(b,c)}\ge e^{-tB}-\delta(k(b,c))$ and $\delta=0$ on $[0,B]$. By $\iint W_b\,\dd\mu(v)\,\dd\mu(a)=1$ the error is at most $h\iint\delta(k(b,c))\,\dd\mu(b)\,\dd\mu(c)=\E^*[\delta(k)/k]$; for $b_0=0$ the selection is empty and there is no error.

The following bounds remain valid after multiplying both sides by a nonnegative function of $k$. With $q=\int W_bu_b\,\dd\mu(b)$, the inequality $q^2\ge2kYq-k^2Y^2$ gives $\xi(1)=h\int q^2\,\dd\mu^2\ge\E^*[2kYu_b-kY^2]$. The two integrals $\int W(a,b,c)\,\dd\xi$ and $\int W(v,b,c)\,\dd\xi$ are bounded, after integrating out $c$, by $\E^*[u_bm_b]$ and $\E^*[u_bl_b]$, which are equal by the symmetry $v\leftrightarrow a$; so the weight $D_{bc}$ costs at most $\frac23\E^*[u_bL_b]$. Reverting to the notation $k,l_1,l_2$ by exchangeability, the wedges contribute the Palm expectation of
\begin{equation}\label{eq:St}
\begin{aligned}
 S_t=e^{-2t^2}\Big[&e^{-t(B+\sigma)}\big(H_0-8\eta\max\{f_{l_1},f_{l_2}\}\big)\Big[2kY-\frac23L\Big]_+\\
 &-H_0e^{-t(B+k)}kY^2-\1\{b_0>0\}H_0\frac{\delta(k)}k\Big].
\end{aligned}
\end{equation}

\subsection{Reduction and certification}\label{sec:sharper-cert}
Combining \eqref{eq:sharper-start} with the three contributions,
\[
 1-R(\infty)\ \ge\ \E^*\Big[I(k)+\int_s^{T_*}\big(D_t+M_t+S_t\big)\,\dd t\Big],
\]
where in $M_t$ and $D_t$ the first pair is $(a,b)$ and in $S_t$ it is the root and the center. Each term is a function of one pair codegree and of the unordered pair of the other two. Averaging over the three choices of the first pair therefore gives a symmetric function $\mathcal B(k_1,k_2,k_3)$, and by exchangeability $1-2/(A^2p)\ge\E^*\mathcal B$. It suffices to show
\[
 \inf_{0\le k_1\le k_2\le k_3}\mathcal B(k_1,k_2,k_3)\ \ge\ \frac3{40} .
\]
The program \texttt{palm\_036\_certificate.cpp} proves this in integer arithmetic with outward rounding. It encloses each exponential by range reduction and alternating Taylor polynomials, integrates over cells of width $10^{-4}$ in $t$ with every factor taken at the appropriate endpoint, uses $\int[F]_+\ge[\int F]_+$ on each half of a parameter interval (so the certified choice of $V$ is constant in $t$ on each half, with $e^{-ta_0}$ at the right endpoint and $\bar l_i$ at the left endpoint, which is admissible at every $t$ there), and bisects boxes of codegrees on a mesh of width $1/2000$ on $[0,2]$, $1/500$ on $[2,8]$, $1/40$ on $[8,40]$ and $1/10$ on $[40,128]$, with $[128,\infty)$ treated as a single tail cell on which all positive terms are dropped. Both one-sided values of $f$ at $2$ are checked. It certifies the bound on $2{,}512{,}488$ boxes, and this proves \cref{thm:sharper}. \qed

For comparison, a floating point search gives $\mathcal B\approx0.07613$ near $k_1=0.3646$, $k_2=0.4000$, $k_3=0.4416$. This value is not certified.

In the dilute limit the right side above is at most $\int_0^\infty\frac t2e^{-7t^2/3}\dd t=3/28$, as in Remark~\ref{rem:triples}: $S_t$ vanishes, $I$ and $D_t$ tend to the nonpositive values $1-e^{s^2}$ and $-4g^2t^3$, and $M_t$ tends to at most $\frac t2e^{-7t^2/3}(1+ct)e^{-ct}(2y-y^2)$. The ceiling comes from Jensen's inequality for the maximal mark in Lemma~\ref{lem:matching}. If one returns to the bound of that lemma before this averaging, keeps the density $4u^3$ of the maximal mark, and passes to the dilute limit under the integral by Fatou's lemma, the codegree costs vanish: for every fixed cutoff $d>0$ we have $\lambda_d\to0$ and $\beta\to0$, hence $\liminf M\ge1$ by Lemma~\ref{lem:M}. The matching events alone then give $\frac12\int_0^1\frac{4u^3}{4+u^2}\,\dd u=1-4\log\frac54>0.10742$ in the dilute limit, which exceeds $3/28$; \cref{thm:capped} gives a stronger conclusion for dilute patterns.

\section{Two sufficient conditions for the value \texorpdfstring{$0.4$}{0.4}}\label{sec:conditional}

In this section we bound $A^2p/6$ for a fixed regular triple pattern. Let
\[
 \Lambda=\E^*k(a,b)
\]
be the untruncated mean normalized codegree.

\begin{theorem}\label{thm:conditional}
For a regular triple pattern, $A^2p/6>0.4$ holds under either of the conditions
\[
 \Lambda\le10^{-4}\qquad\text{or}\qquad\E^*\exp\big(-\tfrac12e^{-1/8}k(a,b)\big)\le0.694 .
\]
\end{theorem}

The second condition is a direct consequence of the void bound. At $t=1/2$, \eqref{eq:loss} and \eqref{eq:Zab} give $q\le\frac18\E^*e^{-tw_0k}\le0.694/8$ with $tw_0=\frac12e^{-1/8}$. Since $R$ is nonincreasing,
\[
 \frac{A^2p}6=\frac1{3R(\infty)}\ge\frac1{3R(1/2)}=\frac{w^2}{24q}\ge\frac{(1-0.694/8)^2}{3\cdot0.694}>0.4005 .
\]
The first condition needs a different argument: we interpolate the removal of all pairs in a link while keeping an exact record of the previous pair penalties.

\subsection{Soft pair penalties}
A \emph{history} $\hist$ is a finite sequence of pairs $(v,s_v)$ of a label $v$ and a penalty $s_v\in[0,1]$, with repetitions allowed. Multiply the unnormalized Gibbs weight of a feasible list by
\[
 \prod_{(v,s_v)\in\hist}\ \prod_{i<j}\big(1-s_vW(v,y_i,y_j)\big),
\]
where $i<j$ runs over pairs of positions. Denote the partition function by $Z(\hist)$, write $\hist+c_\theta$ for the history with $(c,\theta)$ appended, and put $w_\hist(c)=Z(\hist+c_1)/Z(\hist)$. For the empty history, $w_\emptyset(c)$ is the probability that $c$ is insertable, and its average over $c$ is $w$. Let $\alpha=t^2/2$. Given $c$, sample $(a,b)$ from the Palm law conditioned on first label $c$, and independently $\theta$ uniform on $[0,1]$. With $\hist'=\hist+c_\theta$ define
\[
 X=w_{\hist'}(a),\qquad Y'=w_{\hist'+a_1}(b),
\]
where $a_1$ denotes the label $a$ with penalty one.

\begin{lemma}\label{lem:inter}
With expectation over $(a,b,\theta)$,
\[
 -\log w_\hist(c)=\alpha\,\E\big[XY'Q\big],\qquad0\le Q\le1,
\]
where
\[
 1-Q\le\sum_{(v,s_v)\in\hist}s_vW(v,a,b)+t\Big[k(a,b)+\sum_{(v,s_v)\in\hist'}s_v\big(k(v,a)+k(v,b)\big)\Big].
\]
\end{lemma}

\begin{proof}
Write $-\log w_\hist(c)=\int_0^1-\frac{\dd}{\dd\theta}\log Z(\hist+c_\theta)\,\dd\theta$. Differentiating the product over pairs of positions removes the factor of one pair $\{i,j\}$ with $W(c,y_i,y_j)=1$. Shifting the two counts of this pair out of the list, as in \eqref{eq:iterated}, produces the factor $\frac{z^2}2W(c,a,b)$, which equals $\alpha$ times the conditional Palm density of $(a,b)$ given $c$. The two new positions must be feasible against pairs of old positions, which adds the penalties $a_1$ and $b_1$; the corresponding partition ratio is $XY'$. The remaining factors form $Q$: the penalties from $\hist$ on the pair $(a,b)$ itself, and the expectation, under the history $\hist'+a_1+b_1$, of the product over old positions $i$ of the singleton tests $(1-W(a,b,y_i))\prod_{(v,s_v)\in\hist'}(1-s_vW(v,a,y_i))(1-s_vW(v,b,y_i))$. All factors decrease when a position is added, so the shifting argument shows that expected counts under every history are at most $zx_i$. The union bound $1-\prod_i(1-x_i)\le\sum_ix_i$, applied to the factors $1-s_vW$, gives the claimed estimate for $1-Q$. Finally integrate over $\theta$.
\end{proof}

\subsection{The law of labels along a path}
Start at a label of law $x$ with empty history. A step from a node $(c,\hist)$ samples $(a,b,\theta)$ as in Lemma~\ref{lem:inter} and passes either to the first child $(a,\hist+c_\theta)$ or to the second child $(b,\hist+c_\theta+a_1)$. The direction is given by independent fair coins, independent of everything else. After $m$ steps the history has at most $2m$ entries. All expectations below are over the labels, penalties and directions of this path process, with no tilting by partition ratios.

Let $P(a,b)=K(a,b)/p$, the density of the pair marginal of $\PP^*$ with respect to $x\otimes x$. By \eqref{eq:regular} it is the kernel of a symmetric Markov operator on $L^2(x)$ with stationary law $x$, and we write $P^j$ for the density of its $j$-th power.

\begin{lemma}\label{lem:path}
\begin{enumerate}
\item The labels of the path form a stationary Markov chain with kernel $P$ and initial law $x$. The penalty strengths and the directions are independent of the labels.
\item Condition on the directions and on the penalty strengths. Fix a history entry by its time of creation and by its role as a parent or as a first child, so that the choice of the entry does not depend on the labels, and let $v$ be its label and $c$ the current label. Then $(v,c)$ has density $P^j$ with respect to $x\otimes x$ for some $j\ge1$ determined by the fixed data. The same holds for $v$ and either newly sampled child label, and for $c$ and either child label with $j=1$.
\item Consequently $\E[k(v,c')]\le\Lambda$ for every history label $v$ and every child label $c'$, $\E[k(a,b)]=\Lambda$ for the new pair, and $\E[W(v,a,b)]\le\Lambda$ for every history entry fixed as in (2), conditionally on all strengths and directions. Since the history at depth $m$ consists of at most $2m$ such entries, sums over the history are bounded entry by entry.
\end{enumerate}
\end{lemma}

\begin{proof}
(1) Given the current label $c$, the new pair $(a,b)$ has density $W(c,a,b)/p$, so each child label has conditional density $P(c,\cdot)$. This conditional law depends on the past only through $c$, and $\theta$ and the direction are drawn independently of all labels. The strength of every history entry is either such a $\theta$ or the constant one, so the strengths and the directions are independent of the labels. Stationarity of $x$ follows from \eqref{eq:regular}.

(2) By (1), conditioning on directions and strengths does not change the law of the labels. The fixed history entry was added at a fixed earlier step from the node at that step, with current label $c_0$. It is either $c_0$ itself, the parent, or the label $a$ of the first child when the path turned to the second child $b$. In the first case $(c_0,\text{next label})$ has density $P$. In the second case $(a,b)$ has density $p^{-1}\int W(c_0,a,b)\,\dd c_0=P(a,b)$ after averaging over $c_0$, by symmetry of $W$. In both cases the history label is followed by the current label after some number $j-1\ge0$ of further steps, and by (1) these steps act on the current label only. Hence the pair has density $P\circ P^{j-1}=P^j$. Appending one more step for a child label gives $P^{j+1}$.

(3) The operator norm of $P$ on $L^2(x)$ is one and its Hilbert--Schmidt norm satisfies $\|P\|_2^2=\iint K^2/p^2=h^3\Lambda/h^4=\Lambda/h$, using $\iint K(a,b)^2\,\dd a\,\dd b=p\,\E^*K(a,b)=h^3\Lambda$. Hence $\|P^j\|_2\le\|P\|_2$. Also $\|k\|_2^2=\iint K^2/h^2=h\Lambda$. Cauchy--Schwarz gives $\iint P^jk\le\sqrt{\Lambda/h}\sqrt{h\Lambda}=\Lambda$. The pair $(a,b)$ has the Palm pair law by (1), so $\E k(a,b)=\Lambda$. For the last statement condition on the current label $c$ and on $v$; then $\E[W(v,a,b)\mid v,c]=B_2(v,c)$ with
\[
 B_2(v,c)=p^{-1}\iint W(v,a,b)W(c,a,b)\,\dd a\,\dd b .
\]
Here $0\le B_2\le1$ and $\iint B_2=p^{-1}\iint K^2=h\Lambda$, so $\|B_2\|_2^2\le h\Lambda$ and $\iint P^jB_2\le\Lambda$. The independence in (1) shows that all three bounds persist after conditioning on strengths and directions.
\end{proof}

\subsection{Propagation over two generations}
Each step of the path process appends the parent with a strength uniform on $[0,1]$, of mean $1/2$, and on a turn to the second child also the first child with strength one, which happens with probability $1/2$. So at depth $m$ the expected total strength in $\hist$ is $m$, and in $\hist'$ it is $m+1/2$. By Lemma~\ref{lem:inter}, Lemma~\ref{lem:path}(3), which holds conditionally on all strengths, and independence of strengths and labels, at depth $m$
\begin{equation}\label{eq:Qcoin}
 \E(1-Q)\le\Big[m+t\big(1+2(m+\tfrac12)\big)\Big]\Lambda=\big[m+(2m+2)t\big]\Lambda .
\end{equation}
Only the marginal laws of single pairs of labels enter, so no independence between the two children is used.

Let $\chi=-\log w_\hist(c)$ at the current node, let $\zeta$ solve $\zeta=\alpha e^{-2\zeta}$, and let $e_m=\E[(\chi-\zeta)_+]$ at depth $m$. We claim
\begin{equation}\label{eq:two}
 e_m\le\rho\,e_{m+2}+\alpha\big(1-e^{-2\zeta}\big)\big[m+1+(2m+4)t\big]\Lambda,\qquad\rho=2\alpha/e,
\end{equation}
where $e$ is Euler's number. Write $\chi_1=-\log X$ and $\chi_2=-\log Y'$; these are the values of $\chi$ at the two children. Discard $Q\le1$ at the current node and use the pointwise inequality $e^{-\chi_1-\chi_2}\le\frac12(e^{-2\chi_1}+e^{-2\chi_2})$. Since a fair coin selects one of the two children, and $(y)_+$ is convex and nondecreasing, this gives $e_m\le\alpha\E[(e^{-2\chi_{\rm child}}-e^{-2\zeta})_+]$ for the random child. At that child apply Lemma~\ref{lem:inter} and conditional Jensen for $x\mapsto e^{-2\alpha x}$. With $Q'$ the factor of the child and $S'$ the sum of the two values at its children, convexity in $Q'$ gives
\[
 e^{-2\alpha Q'e^{-S'}}\le(1-Q')+Q'\exp\big(-2\alpha e^{-S'}\big).
\]
The function $y\mapsto\exp(-2\alpha e^{-y})$ equals $e^{-2\zeta}$ at $y=2\zeta$ and has derivative in $[0,1/e]$. Subtracting $e^{-2\zeta}$ and writing $1-Q'+Q'y-e^{-2\zeta}=(1-Q')(1-e^{-2\zeta})+Q'(y-e^{-2\zeta})$, we get
\[
 \big(e^{-2\alpha Q'e^{-S'}}-e^{-2\zeta}\big)_+\le(1-Q')\big(1-e^{-2\zeta}\big)+\frac1e\big(S'-2\zeta\big)_+ .
\]
Bound $(S'-2\zeta)_+$ by the sum of the excesses over $\zeta$ of the two values at the children of the child. A fair coin selects one of them, which is a node at depth $m+2$ of the path process, so the expectation of this sum is $2e_{m+2}$. The term $\E(1-Q')$ at depth $m+1$ is bounded by \eqref{eq:Qcoin}. Together these give \eqref{eq:two}. Every step uses a pointwise inequality followed by an average over one coin, so the joint law of siblings is never factored.

\begin{proof}[Proof of \cref{thm:conditional}]
For $t<\sqrt e$ we have $\rho<1$, and $e_m\le\alpha$ at every depth. Iterating \eqref{eq:two} from depth zero,
\[
 e_0\le C_t\Lambda,\qquad C_t=\alpha\big(1-e^{-2\zeta}\big)\Big(\frac{1+4t}{1-\rho}+\frac{2\rho(1+2t)}{(1-\rho)^2}\Big).
\]
By Jensen, $w\ge\exp(-\E\chi)\ge\exp(-\zeta-C_t\Lambda)$ at the root. Choose $\zeta=0.415$ and $\alpha=\zeta e^{2\zeta}$. Then $t=\sqrt{2\alpha}<1.38$, $\rho<0.701$ and $C_t<43.2$. For $\Lambda\le10^{-4}$, the monotonicity of $R$ and its limiting value $R(\infty)=2/(A^2p)$ from Lemma~\ref{lem:flow}, together with $R(t)=(1-w)/(\alpha w^2)$, give $A^2p/6\ge1/(3R(t))=\alpha w^2/(3(1-w))>0.4003$. The Taylor bounds and rational comparisons are in the program \texttt{coupling\_cert.py} (Appendix~\ref{app:verify}).
\end{proof}

\begin{example}
Let $\X=\mathbb F_3^d$, of size $n=3^d$, with the uniform law, and forbid triples summing to zero. Then $p=1/n$ and $k\equiv n^{-1/2}$, so the first condition holds for $d\ge17$, while both conditions fail for $d=2$. Here a triple with two equal labels $a,a,b$ sums to zero only if $b=a$, so a feasible list uses each label at most twice, and its distinct labels form a set with no three distinct elements summing to zero, that is, a cap. Conversely, every cap with each element used twice is feasible. Hence $A=2\,r_3(\mathbb F_3^d)$, where $r_3(\mathbb F_3^d)$ is the maximum size of a cap in $\mathbb F_3^d$, and
\[
 \frac{A^2p}6=\frac{2\,r_3(\mathbb F_3^d)^2}{3^{d+1}} .
\] Since $\{0,1\}^d$ is a cap (a coordinate sum in $\{0,1,2,3\}$ divisible by three forces equal coordinates), $r_3(\mathbb F_3^d)\ge2^d$ and
\[
 \frac{A^2p}6\ \ge\ \frac23\Big(\frac43\Big)^d .
\]
Already for $d=2$, where both conditions of \cref{thm:conditional} fail, this gives $A^2p/6\ge32/27>0.4$, so the failure of both conditions need not indicate proximity to extremality. Disjoint complete classes of equal mass, where a triple is forbidden exactly when its labels lie in one class, satisfy the second condition. The two conditions do not cover all regular patterns.
\end{example}

\begin{corollary}[Dilute limit]\label{cor:dilute}
Along any sequence of regular triple patterns with $\Lambda\to0$, for each fixed $0<t<\sqrt e$ the insertion probability $w$ converges to the unique $w_t\in(0,1)$ with $w_t=\exp(-t^2w_t^2/2)$. In particular
\[
 \liminf\frac{A^2p}6\ \ge\ \frac1{6(1-e^{-1/2})}>0.4235 .
\]
\end{corollary}

\begin{proof}
Fix $0<t<\sqrt e$. Iterating \eqref{eq:two} from depth zero or from depth one gives $e_0,e_1=O_t(\Lambda)$. At the root, Lemma~\ref{lem:inter} and the unit Lipschitz bound for $y\mapsto e^{-y}$ on $[0,\infty)$ give
\[
 \E\big[(\zeta-\chi)_+\big]\le\alpha\big(\E[1-Q]+2e_1\big).
\]
Hence $\chi\to\zeta$ in $L^1$, so $w\to e^{-\zeta}$, and $e^{-\zeta}=w_t$ since $\zeta=\alpha e^{-2\zeta}$. Consequently $\liminf A^2p/6\ge\alpha w_t^2/(3(1-w_t))$. Letting $t\uparrow\sqrt e$, continuity and uniqueness give $w_t\to e^{-1/2}$ and the stated bound.
\end{proof}

The bound on $\liminf A^2p/6$ is a by-product: Remark~\ref{rem:dlr} shows that $A^2p\to\infty$ as $\Lambda_2\to0$. The content of Corollary~\ref{cor:dilute} is the limiting insertion law.

The limit $w_t$ is a Belief Propagation fixed point. Jenssen, Perkins, Potukuchi and Simkin~\cite{jpps-bp,jpps-rs} study the logarithmic asymptotics of the probability that a random subset of the vertices of a sparse hypergraph is independent in the critical regime. In~\cite{jpps-bp} they show, under structural conditions on the hypergraph, that the logarithmic asymptotics of this probability are determined by the Bethe free energy at the unique Belief Propagation fixed point, up to the uniqueness threshold of the hard-core model on the infinite regular linear hypertree. In~\cite{jpps-rs} they give a variational formula, the replica symmetric Bethe free energy, throughout the critical regime. For $3$-uniform regular hypergraphs the fixed-point equation of~\cite{jpps-bp} $x=ce^{-x^2}$ becomes $w_t=\exp(-t^2w_t^2/2)$ under $c=t/\sqrt2$ and $x=cw$, and the threshold $c<\sqrt{e/2}$ becomes $t<\sqrt e$. Their hypotheses are conditions on the hypergraph: in~\cite{jpps-bp}, besides bounds on the codegrees, the number of pairs completing both of two distinct vertices to an edge must be $o(\Delta)$, where $\Delta$ is the maximum degree. Our hypothesis is a Palm moment of the pattern, and Example~\ref{ex:cap} satisfies $\Lambda_2\to0$ although two of its vertices share almost all of their links. Our statement concerns the insertion probability rather than the free energy.

\begin{remark}[Thinning to a linear system]\label{rem:dlr}
For the independence number alone, the theorem of Duke, Lefmann and R\"odl~\cite{dlr} (see also~\cite{kmv}) gives a stronger asymptotic statement: $A^2p=\Omega(\log(1/\Lambda_2))$ as $\Lambda_2=\E^*\min\{k(a,b),2\}\to0$, and in particular $A^2p=\Omega(\log(1/\Lambda))$ as $\Lambda\to0$. Set $b=\Lambda_2^{-1/4}$, so $b>1/2$ since $\Lambda_2\le2$, and draw $n=\lfloor b/h\rfloor$ independent labels, taking the positions as vertices and the forbidden triples as edges. The expected number of edges is at most $nb^2/6$. Given an edge, the probability that another position completes one of its three pairs is at most $\sum_i\min\{1,bk_i\}\le b\sum_i\min\{k_i,2\}$ in terms of its pair codegrees, so by exchangeability the expected number of edges sharing two vertices with another edge is at most $(nb^2/6)\cdot3b\Lambda_2=nb^3\Lambda_2/2=o(n)$. Fix a realization with at most $nb^2$ edges and at most $n/2$ such edges and delete one vertex from each of them. The remaining linear triple system has at least $n/2$ vertices and average degree at most $6b^2$, so it has an independent set of size $\Omega(n\sqrt{\log b}/b)$. This independent set is a feasible list, which gives the claim. The interpolation above instead supplies an explicit threshold and the limiting insertion law.
\end{remark}

\subsection{Capping the Palm moment}\label{sec:capped}
The first condition of \cref{thm:conditional} is sensitive to a thin tail of large codegrees, since $\Lambda=\E^*k$ is an untruncated mean. For $D\ge2$ put
\[
 \Lambda_D=\E^*\min\{k(a,b),D\}\le\Lambda .
\]

\begin{theorem}\label{thm:capped}
For a regular triple pattern with $\Lambda_2\le10^{-4}$ we have $A^2p/6>0.4004$. Corollary~\ref{cor:dilute} holds for every sequence of regular triple patterns with $\Lambda_2\to0$.
\end{theorem}

\begin{proof}
Use $\dd\mu=h^{-1}\dd x$, so that the Markov operator of Lemma~\ref{lem:path} has kernel $k$ relative to $\mu$, and write $k^{(j)}$ for its $j$-step kernel; a pair of labels $j\ge1$ steps apart has law $hk^{(j)}\,\dd\mu^2$. It suffices to prove \eqref{eq:Qcoin} with $\Lambda_D$ in place of $\Lambda$ for $D\ge\max\{2,2/t\}$, since all later steps of the proof of \cref{thm:conditional} and of Corollary~\ref{cor:dilute} use only \eqref{eq:Qcoin}.

\emph{Pairs.} Let $\Psi(x)=\int_0^x\min\{u,D\}\,\dd u$. Convexity gives $(k^{(j)}-k)\min\{k,D\}\le\Psi(k^{(j)})-\Psi(k)$. For fixed second argument $c$, $k^{(j)}(v,c)=\int k(v,u)k^{(j-1)}(u,c)\,\dd\mu(u)$ averages $k(v,\cdot)$ against a probability measure, so by Jensen's inequality and $\int k^{(j-1)}(u,c)\,\dd\mu(c)=1$ we get $\int\Psi(k^{(j)})\,\dd\mu^2\le\int\Psi(k)\,\dd\mu^2$. Hence $h\int k^{(j)}\min\{k,D\}\,\dd\mu^2\le\Lambda_D$.

\emph{Triples.} Let $v$ be a history label $j\ge1$ steps from the current label $c$, and let $(a,b)$ be sampled at $c$. Put $p_H=\PP^*(k>D)$ and $\lambda_L=\E^*[k\1\{k\le D\}]$, so that $\Lambda_D=\lambda_L+Dp_H$. Split the first step of $k^{(j)}$ into the kernels $k\1\{k\le D\}$ and $k\1\{k>D\}$. The heavy step costs at most $p_H$, and the event $k(a,b)>D$ costs at most $p_H$ by the Palm pair marginal. The remaining part is bounded through
\[
 B_L(v,c)=\iint_{k(a,b)\le D}W(v,a,b)W(c,a,b)\,\dd\mu(a)\,\dd\mu(b)\in[0,1],\qquad h\int B_L\,\dd\mu^2=\lambda_L .
\]
The light kernel has Hilbert--Schmidt norm squared $\lambda_L/h$, which does not increase under further steps, since the Markov operator has norm one on $L^2(\mu)$. The Cauchy--Schwarz inequality bounds the remaining contribution by $\lambda_L$. So $\E W(v,a,b)\le\lambda_L+2p_H\le\Lambda_D$, where $D\ge2$ is used.

\emph{Penalties.} In the proof of Lemma~\ref{lem:inter} group the factors of $Q$ by history entry and child. For each group the failure probability is at most one and at most its expected count, so each singleton term $x$ of the union bound may be replaced by $\min\{1,x\}$. For a strength $\theta$ uniform on $[0,1]$ and independent of the labels, $\E_\theta\min\{1,t\theta k\}\le(t/2)\min\{k,D\}$ when $D\ge2/t$; for strength one, $\min\{1,tk\}\le t\min\{k,D\}$. These bounds are applied after fixing the directions and the role of each entry and then averaging over the strengths. The binary terms $s_vW(v,a,b)$ are bounded by the triple estimate, and the newest parent and children have the Palm pair law. This proves \eqref{eq:Qcoin} with $\Lambda_D$.

\emph{Constants.} At $\zeta=0.415$ we have $t=\sqrt{2\zeta e^{2\zeta}}>1$, so $D=2$ is admissible. The rational computation in \texttt{palm\_local\_checks.py} gives $C_t<43.121$ and $\alpha w^2/(3(1-w))>0.4004$ for $\Lambda_2\le10^{-4}$. For the corollary, fix $0<t<\sqrt e$ and take $D=\max\{2,2/t\}$; then $\Lambda_D\le(D/2)\Lambda_2\to0$.
\end{proof}

\begin{example}\label{ex:cap}
\Cref{thm:capped} applies to patterns outside \cref{thm:conditional}. Take labels uniform in the cyclic group of order $n=3b^4$, with $b$ odd, and fix $b$ residues that are all $1\bmod3$. Forbid every triple with a repeated label and every triple whose sum lies in this set. For a fixed first label there are $3n-2$ ordered pairs giving a repetition, and for each chosen sum exactly three of its $n$ solutions have a repetition, since $2$ is invertible and the sum is never three times a label. Hence the pattern is regular with $p=(3n-2+b(n-3))/n^2$. The diagonal has $K(a,a)=1$ and Palm probability $1/(np)$, and off the diagonal $K\le(b+2)/n$. Thus
\[
 \Lambda_2\le\frac2{np}+\frac{b+2}{n\sqrt p}\to0,\qquad \Lambda\ge\frac1{np^{3/2}}\to\infty
\]
as $b\to\infty$, and the expectation in the second condition of \cref{thm:conditional} tends to one. So both conditions of \cref{thm:conditional} fail for large $b$, while \cref{thm:capped} applies. Take the residues $1,4,\dots,3b-2$ and consider the $3$-graph on the $n$ labels whose edges are the triples of distinct labels with sum in this set. Every vertex has degree at most $b(n-1)/2$, while the sums of the pairs completing $v$ and those completing $v+3$ to an edge have $b-1$ values in common, so these two vertices have at least $(b-1)(n-5)/2$ completing pairs in common. The ratio of the two numbers tends to one, so this hypergraph sequence violates the condition of~\cite{jpps-bp} recalled after Corollary~\ref{cor:dilute}. The example makes no claim of near extremality.
\end{example}

\subsection{Quantitative convergence up to the critical activity}\label{sec:critical}
The contraction factor $\rho=t^2/e$ of \eqref{eq:two} equals one at $t=\sqrt e$. In this subsection we replace the path process by a linearization of the insertion law around its fixed point, which gives a linear rate for the mean insertion probability uniformly up to and including the critical activity. In this subsection $w_\emptyset(c;t)$ and $w(t)$ denote the quantities $w_\emptyset(c)$ and $w$ of \cref{sec:conditional} at scaled activity $t$, and $w_t\in(0,1)$ is the unique solution of $w_t=\exp(-t^2w_t^2/2)$, which exists for every $t>0$ since the right side decreases in $w_t$.

\begin{theorem}\label{thm:critical}
There is an absolute constant $C$ such that for every regular triple pattern, with $\Lambda_2=\E^*\min\{k(a,b),2\}$ and $\ell=\log(2e^e/\Lambda_2)$,
\begin{equation}\label{eq:crit-mean}
 \sup_{0<t\le\sqrt e}\big|w(t)-w_t\big|\le C\,\Lambda_2
\end{equation}
and
\begin{equation}\label{eq:crit-label}
 \sup_{0<t\le\sqrt e}\ \E_{c\sim x}\big|w_\emptyset(c;t)-w_t\big|\le C\,\frac{\Lambda_2\,\ell}{\log\ell}.
\end{equation}
Moreover $\E_{c\sim x}|w_\emptyset(c;t)-w_t|\le C\Lambda_2/(1-t^2/e)$ for $0<t<\sqrt e$, and $w(\sqrt e)\to e^{-1/2}$ along every sequence of regular triple patterns with $\Lambda_2\to0$. The value $C=3\cdot10^6$ is admissible.
\end{theorem}

Since $\Lambda_2\le2$ we have $\ell\ge e$, and $\ell/\log\ell=(1+o(1))\log(1/\Lambda_2)/\log\log(1/\Lambda_2)$ as $\Lambda_2\to0$.

\begin{example}[Disjoint unions and optimality of the mean rate]\label{ex:mean-opt}
Let $(W_j,x_j)$, $j\in J$, be regular triple patterns on disjoint finite alphabets $\X_j$, with $p_j=p(W_j,x_j)$ and $h_j=\sqrt{p_j}$, and let $c_j>0$ with $\sum_jc_j=1$. On $\X=\bigsqcup_j\X_j$ let $W$ equal $W_j$ on $\X_j^3$ and vanish on every triple meeting two alphabets, and put $x=\sum_jc_jx_j$. Then $W$ is symmetric with $W(i,i,i)=1$, and for $i\in\X_j$
\[
 \int W(i,b)\,\dd x^{\otimes2}(b)=c_j^2p_j .
\]
Hence $(W,x)$ is regular if and only if $c_j^2p_j$ does not depend on $j$, that is, $c_j\propto p_j^{-1/2}$. In that case $p=c_j^2p_j$ and $h=c_jh_j$ for every $j$, and the following hold.
\begin{enumerate}
\item For $a,b\in\X_j$ we have $K(a,b)=c_jK_j(a,b)$, so $k(a,b)=k_j(a,b)$; for labels in different alphabets $K(a,b)=0$. A Palm edge lies in $\X_j$ with probability $c_j^3p_j/p=c_j$, and conditionally it has the Palm law of $(W_j,x_j)$. Therefore $\Lambda_2=\sum_jc_j\Lambda_2^{(j)}$, where $\Lambda_2^{(j)}$ is the capped moment of $(W_j,x_j)$.
\item The Poisson counts on $\X_j$ at activity $z$ have means $zc_jx_j$, and the scaled activity of $(W_j,x_j)$ at activity $zc_j$ is $zc_jh_j=zh=t$. Since every forbidden triple lies in one alphabet, a list is feasible if and only if each of its restrictions is feasible. The Poisson counts on different alphabets are independent, so $\mu_t$ is the product of the Gibbs laws $\mu_t^{(j)}$ of the components, each at the same scaled activity $t$. A label $c\in\X_j$ can be inserted if and only if it can be inserted into the restriction to $\X_j$. Hence $w_\emptyset(c;t)=w_\emptyset^{(j)}(c;t)$ for $c\in\X_j$, and $w(t)=\sum_jc_jw^{(j)}(t)$.
\end{enumerate}
A single label $v$ with $W(v,v,v)=1$ is a regular pattern with $p=h=1$, $k\equiv1$ and $\Lambda_2=1$. Its Gibbs list is a Poisson count of mean $t$ conditioned to be at most two, and $v$ can be inserted if and only if the count is at most one, so its insertion probability is
\[
 g(t)=\frac{1+t}{1+t+t^2/2},\qquad \gamma=g(\sqrt e)-e^{-1/2}=0.05435\ldots .
\]
For the second component take $\X_0=\mathbb F_3^d$ with the uniform law and forbid the triples summing to zero, as in the example following \cref{thm:conditional}. There $p_0=3^{-d}$ and $k\equiv3^{-d/2}$, so $\Lambda_2^{(0)}=3^{-d/2}$. Let $\X$ be the disjoint union of $\X_0$ and $m$ single labels. Regularity forces the masses $c$ on each single label and $3^{d/2}c$ on $\X_0$, with
\[
 c=\frac1{m+3^{d/2}},\qquad \Lambda_2=mc+3^{d/2}c\cdot3^{-d/2}=(m+1)c .
\]
By (2) and \eqref{eq:crit-mean} applied to the component $\X_0$,
\[
 \big|w(t)-w_t-mc\,(g(t)-w_t)\big|=3^{d/2}c\,\big|w^{(0)}(t)-w_t\big|\le C\,3^{d/2}c\,\Lambda_2^{(0)}=Cc .
\]
At $t=\sqrt e$, where $w_t=e^{-1/2}$, this gives
\[
 \Big|\frac{w(\sqrt e)-e^{-1/2}}{\Lambda_2}-\gamma\Big|\le\frac{C+\gamma}{m+1}.
\]
Take $m=d$. Then $\Lambda_2=(d+1)/(d+3^{d/2})\to0$ and $(w(\sqrt e)-e^{-1/2})/\Lambda_2\to\gamma>0$ as $d\to\infty$, so the order $\Lambda_2$ in \eqref{eq:crit-mean} cannot be improved.

\end{example}

We do not know whether the factor $\ell/\log\ell$ in \eqref{eq:crit-label} is necessary. A layered construction, in which a defect of a few labels propagates with alternating signs through many sparse layers, suggests that it is, but we have not completed the argument.

\emph{Notation.} Throughout the proof fix $0<t\le\sqrt e$ and write $\delta=\Lambda_2$, $\alpha=t^2/2$, $\E=\E_{\mu_t}$ for the Gibbs list $n$ of \cref{sec:flow}, and $\|\cdot\|_s$ for norms in $L^s(x)$. Let $\zeta=\alpha w_t^2$. Then $w_t=e^{-\zeta}$ and $\zeta e^{2\zeta}=\alpha$; since $\zeta\mapsto\zeta e^{2\zeta}$ is increasing and equals $e/2$ at $\zeta=1/2$, we have $0<\zeta\le1/2$. As in the proof of \cref{thm:capped} let $\dd\mu=h^{-1}\dd x$, so that $k$ is the kernel of the Markov operator $P$ of Lemma~\ref{lem:path} relative to $\mu$, $(Pf)(v)=\int k(v,d)f(d)\,\dd\mu(d)$, and write $k^{(j)}$ for the kernel of $P^j$. The operator $P$ is self-adjoint on $L^2(x)$, and since it is a Markov operator preserving $x$, it is a contraction on every $L^s(x)$ and $\int Pf\,\dd x=\int f\,\dd x$. A pair of labels $(d,a)$ is \emph{$j$ steps apart} if it has law $hk^{(j)}\,\dd\mu^{\otimes2}$, that is, the law of the two ends of $j$ steps of $P$ started from $x$. For a label $v$ let
\[
 \E^*_v\big[g(a,b)\big]=\iint g(a,b)\,W(v,a,b)\,\dd\mu(a)\,\dd\mu(b)
\]
be the Palm law of the last two coordinates given that the first equals $v$; by \eqref{eq:regular} it is a probability law, each of $a$ and $b$ has law $P(v,\cdot)$ under it, and $\int\E^*_v[g(v,a,b)]\,\dd x(v)=\E^*g$. For labels $a,b$ let $C_{ab}=\{c:W(a,b,c)=1\}$, of $x$-mass $K(a,b)=hk(a,b)$. Put
\[
 c_t=\max\{t,\tfrac12\},\qquad \beta_t=\alpha(1+2c_t).
\]

For a feasible list $n$ and a label $v$, let $N_v(n)$ be the number of unordered pairs of distinct positions $\{i,j\}$ of $n$ with $W(v,y_i,y_j)=1$, where $y_i$ is the label of position $i$. Since $n$ is feasible, $v$ can be inserted if and only if $N_v(n)=0$, so
\[
 I_v(n)=\1\{N_v(n)=0\}=\1_{G(n+v)},\qquad \E I_v=w_\emptyset(v;t).
\]
Define
\[
 Y_v(n)=\alpha\,\E^*_v\big[I_a(n)I_b(n)\big]\in[0,\alpha],\qquad F_v(n)=e^{-Y_v(n)}\in(0,1].
\]
For labels $a,b$ let $J_{ab}(n)=\1_{G(n+a+b)}$, and let $M_{ab}(n)$ be the indicator that some position of $n$ has its label in $C_{ab}$. Write $n'\supseteq n$ if $n'$ arises from $n$ by adding positions. Every link edge of a label in $n$ is a link edge in $n'$, so $I_d(n')\le I_d(n)$ for every label $d$, and $Y_v(n')\le Y_v(n)$.

\begin{lemma}\label{lem:crit-moments}
Let $j\ge1$.
\begin{enumerate}
\item For all labels $a,b$, $\E M_{ab}\le\min\{1,tk(a,b)\}\le c_t\min\{k(a,b),2\}$.
\item If $(d,a)$ are $j$ steps apart, then $\E\min\{k(d,a),2\}\le\delta$, and hence $\E\min\{1,tk(d,a)\}\le c_t\delta$.
\item If $(d,a)$ are $j$ steps apart and, given $(d,a)$, the pair $(c,e)$ has law $\E^*_a$, then $\E W(d,c,e)\le\delta$.
\end{enumerate}
\end{lemma}

\begin{proof}
(1) By \eqref{eq:insertion} with $F(n,a')=\1\{a'\in C_{ab}\}$, the expected number of positions of $n$ with label in $C_{ab}$ is $z\E\int_{C_{ab}}\1_{G(n+a')}\,\dd a'\le zx(C_{ab})=zhk(a,b)=tk(a,b)$, and $M_{ab}$ is at most this number and at most one. If $k\le2$ then $\min\{1,tk\}\le t\min\{k,2\}$, and if $k>2$ then $\min\{1,tk\}\le1=\frac12\min\{k,2\}$.

(2) For $j=1$ the pair has the Palm pair law and the expectation equals $\delta$. For $j\ge2$ let $\Psi(y)=\int_0^y\min\{s,2\}\,\dd s$. Convexity gives $(k^{(j)}-k)\min\{k,2\}\le\Psi(k^{(j)})-\Psi(k)$ pointwise. For fixed second argument $a$, $k^{(j)}(d,a)=\int k(d,u)k^{(j-1)}(u,a)\,\dd\mu(u)$ averages $k(d,\cdot)$ against the probability density $k^{(j-1)}(\cdot,a)$, so Jensen's inequality and $\int k^{(j-1)}(u,a)\,\dd\mu(a)=1$ give $\int\Psi(k^{(j)})\,\dd\mu^{\otimes2}\le\int\Psi(k)\,\dd\mu^{\otimes2}$. Therefore $\E\min\{k(d,a),2\}=h\int k^{(j)}\min\{k,2\}\,\dd\mu^{\otimes2}\le h\int k\min\{k,2\}\,\dd\mu^{\otimes2}=\delta$. The second bound follows from (1).

(3) Put $\lambda_L=\E^*[k\1\{k\le2\}]$ and $p_H=\PP^*(k>2)$, so that $\delta=\lambda_L+2p_H$, and split $k=k_L+k_H$ with $k_L=k\1\{k\le2\}$. With
\[
 B(d,a)=\iint W(d,c,e)W(a,c,e)\,\dd\mu(c)\,\dd\mu(e)\in[0,1],
\]
we have $\E W(d,c,e)=h\int k^{(j)}B\,\dd\mu^{\otimes2}$. Split $B=B_L+B_H$ according to $k(c,e)\le2$ or $k(c,e)>2$. Since $B_H(d,a)\le\E^*_a[\1\{k(c,e)>2\}]$ and $\int k^{(j)}(d,a)\,\dd\mu(d)=1$, the part with $B_H$ is at most $p_H$. Write $k^{(j)}=k_L\ast k^{(j-1)}+k_H\ast k^{(j-1)}$ for the decomposition of the first step, with $k^{(0)}\ast$ the identity. Since $B_L\le1$, the heavy first step contributes at most $h\int k_H\,\dd\mu^{\otimes2}=p_H$. The kernel $k_L\ast k^{(j-1)}$ is that of $T_LP^{j-1}$, where $T_L$ has kernel $k_L$; as $P$ has norm one on $L^2(\mu)$, its Hilbert--Schmidt norm is at most $\|k_L\|_{L^2(\mu^{\otimes2})}=(\lambda_L/h)^{1/2}$. Also $\int B_L^2\le\int B_L\,\dd\mu^{\otimes2}=\int\E^*_a[k(c,e)\1\{k(c,e)\le2\}]\,\dd\mu(a)=\lambda_L/h$, using $\int W(d,c,e)\,\dd\mu(d)=k(c,e)$. The Cauchy--Schwarz inequality bounds the light part by $h\cdot\lambda_L/h=\lambda_L$. Hence $\E W(d,c,e)\le\lambda_L+2p_H=\delta$.
\end{proof}

All label configurations below are built from a label of law $x$ by steps of $P$ and by Palm samples $\E^*_v$, each drawn independently given its parent. For example, if $v\sim x$, $(a,b)\sim\E^*_v$ and $d\sim P(v,\cdot)$ independently given $v$, then $(d,a)$ are two steps apart, and $(v,a,b)$ has the law $\PP^*$, so that, given $a$, the label $b$ has law $P(a,\cdot)$. Lemma~\ref{lem:crit-moments} is applied to such configurations with $j\le3$.

\begin{lemma}[Palm--Poisson replacement]\label{lem:crit-replace}
\begin{enumerate}
\item For every label $v$ and every function $H$ on feasible lists with $|H|\le1$,
\[
 \big|\E[H(I_v-F_v)]\big|\le\alpha\,\E^*_v\big[\varepsilon_v(a,b)\big]+\alpha\,\E^*_v\E\big[J_{ab}(n)\,|H(n)-H(n+a+b)|\big],
\]
where, with $m_{ij}=\E M_{ij}$,
\[
 \varepsilon_v(a,b)=m_{ab}+m_{va}+m_{vb}+2\alpha\int k(v,d)\big(W(d,a,b)+m_{da}+m_{db}\big)\,\dd\mu(d).
\]
\item With $A_1=\alpha(3c_t+2\beta_t)$,
\begin{equation}\label{eq:crit-one}
 \int\big|\E I_v-\E F_v\big|\,\dd x(v)\le A_1\delta .
\end{equation}
\item Let $\theta\in\{0,1\}$ and let $H_v(n)\in[-1,1]$ satisfy $|H_v(n)-H_v(n')|\le\theta|Y_v(n)-Y_v(n')|$ for all feasible $n'\supseteq n$. With $A_2=2A_1+\beta_t+2\alpha\beta_t$,
\begin{equation}\label{eq:crit-two}
 \Big|\int\E\,\E^*_v\big[H_v(I_aI_b-F_aF_b)\big]\,\dd x(v)\Big|\le\big(A_2+4\theta\alpha\beta_t\big)\delta .
\end{equation}
\end{enumerate}
\end{lemma}

The hypothesis of (3) holds with $\theta=0$ for $H_v(n)=\sigma(v)$ with $|\sigma|\le1$, and with $\theta=1$ for $H_v=F_v-w_t$, since $e^{-y}$ is $1$-Lipschitz on $[0,\infty)$ and $F_v,w_t\in(0,1]$.

\begin{proof}
(1) For $0\le s\le1$ put $g_s=He^{-(1-s)Y_v}$ and $\Phi(s)=\E[g_s(1-s)^{N_v}]$, with $0^0=1$. Then $\Phi(1)=\E[HI_v]$ and $\Phi(0)=\E[HF_v]$. Feasible lists have at most $A$ positions, so $\Phi$ is a polynomial in $s$ and the exponentials $e^{sY_v}$, hence continuously differentiable on $[0,1]$. For $0\le s<1$
\[
 \Phi'(s)=\E\big[Y_v\,g_s(1-s)^{N_v}\big]-\E\big[N_v(1-s)^{N_v-1}g_s\big].
\]
By the definition of $Y_v$ and Fubini, the first term equals $\alpha\E^*_v\E[I_aI_b\,g_s(1-s)^{N_v}]$. In the second term, $2N_v(n)(1-s)^{N_v(n)-1}g_s(n)$ is the sum over ordered pairs $(p_1,p_2)$ of distinct positions of $F(n-p_1-p_2;y_{p_1},y_{p_2})$, where
\[
 F(m;a,b)=W(v,a,b)\,(1-s)^{N_v(m+a+b)-1}g_s(m+a+b),
\]
and $N_v(m+a+b)\ge1$ when $W(v,a,b)=1$. For a list $m$ and labels $a,b$ with $W(v,a,b)=1$, the link edges of $v$ in $m+a+b$ are those of $v$ in $m$, the pair of the two new positions, and the pairs of one new and one old position that complete $v$. Hence
\[
 N_v(m+a+b)-1=N_v(m)+L_{ab}(m),
\]
where $L_{ab}(m)$ is the number of positions of $m$ with label in $C_{va}$ plus the number with label in $C_{vb}$. By \eqref{eq:iterated} with $j=2$, and $\frac{z^2}2W(v,a,b)\,\dd x(a)\,\dd x(b)=\alpha W(v,a,b)\,\dd\mu(a)\,\dd\mu(b)$ since $z^2h^2=t^2$,
\[
 \E\big[N_v(1-s)^{N_v-1}g_s\big]=\alpha\,\E^*_v\E\big[J_{ab}(n)(1-s)^{N_v(n)+L_{ab}(n)}g_s(n+a+b)\big].
\]
Here and below a term containing $g_s(n+a+b)$ or $Y_v(n+a+b)$ carries the factor $J_{ab}(n)$, and is read as $0$ when $J_{ab}(n)=0$, that is, when $n+a+b$ is not feasible. Therefore, for $0\le s<1$,
\[
 \Phi'(s)=\alpha\,\E^*_v\E\Big[(1-s)^{N_v}\Big(I_aI_b\,g_s(n)-J_{ab}(1-s)^{L_{ab}}g_s(n+a+b)\Big)\Big].
\]
A list $n+a+b$ is feasible if and only if $a$ and $b$ are insertable into $n$ and no position of $n$ completes $\{a,b\}$, so $J_{ab}=I_aI_b(1-M_{ab})$. Also $1-(1-s)^{L_{ab}}\le\1\{L_{ab}\ge1\}\le M_{va}+M_{vb}$. Writing $n'=n+a+b$ and using $|g_s|\le1$, $(1-s)^{N_v}\le1$,
\[
 \big|I_aI_b\,g_s(n)-J_{ab}(1-s)^{L_{ab}}g_s(n')\big|\le M_{ab}+M_{va}+M_{vb}+J_{ab}\big|g_s(n)-g_s(n')\big| .
\]
On $\{J_{ab}=1\}$ the list $n'$ is feasible, and since $|H(n')|\le1$ and $y\mapsto e^{-(1-s)y}$ is $1$-Lipschitz on $[0,\infty)$,
\[
 |g_s(n)-g_s(n')|\le|H(n)-H(n')|+|Y_v(n)-Y_v(n')| .
\]
For every label $d$, $I_d(n)-I_d(n')\in\{0,1\}$, and it equals one only if a new link edge of $d$ appears: the pair of new positions, which requires $W(d,a,b)=1$, or a pair of one new and one old position, which requires $M_{da}(n)=1$ or $M_{db}(n)=1$. Hence
\begin{equation}\label{eq:crit-dI}
 0\le I_d(n)-I_d(n')\le W(d,a,b)+M_{da}(n)+M_{db}(n).
\end{equation}
Since $I_{a'}I_{b'}(n)-I_{a'}I_{b'}(n')\le(I_{a'}(n)-I_{a'}(n'))+(I_{b'}(n)-I_{b'}(n'))$ and both coordinates of $\E^*_v$ have law $P(v,\cdot)$,
\begin{equation}\label{eq:crit-dY}
 0\le Y_v(n)-Y_v(n')\le2\alpha\int k(v,d)\big(W(d,a,b)+M_{da}(n)+M_{db}(n)\big)\,\dd\mu(d).
\end{equation}
Taking expectations over $n$ gives this bound for $|\Phi'(s)|$ when $0\le s<1$, and by continuity of $\Phi'$ also at $s=1$. Since $\Phi$ is continuously differentiable, $|\Phi(1)-\Phi(0)|\le\int_0^1|\Phi'(s)|\,\dd s$, which gives (1).

(2) Take $H=1$ in (1) and integrate over $v\sim x$. Then $(v,a,b)$ has the law $\PP^*$, so $(a,b)$, $(v,a)$ and $(v,b)$ are one step apart, and with $d\sim P(v,\cdot)$ the pair $(d,v)$ is one step apart, $(a,b)$ has law $\E^*_v$ given $(d,v)$, and the pairs $(d,a)$ and $(d,b)$ are two steps apart. Lemma~\ref{lem:crit-moments} gives $\int\E^*_v[\varepsilon_v]\,\dd x(v)\le3c_t\delta+2\alpha(\delta+2c_t\delta)$, which is \eqref{eq:crit-one} after multiplication by $\alpha$.

(3) Write $I_aI_b-F_aF_b=(I_a-F_a)I_b+F_a(I_b-F_b)$, and let $T_1$, $T_2$ be the corresponding parts of the left side of \eqref{eq:crit-two}. Let $v\sim x$ and $(a,b)\sim\E^*_v$.

For $T_1$ apply (1) at the label $a$, with the test function $H'=H_vI_b$ for fixed $v,b$, and with $(c,e)\sim\E^*_a$ drawn independently given $a$. Since $a$ has law $x$, the terms $\alpha\E^*_a[\varepsilon_a(c,e)]$ contribute at most $A_1\delta$ as in (2). For the test function, on $\{J_{ce}=1\}$ with $n'=n+c+e$,
\[
 |H'(n)-H'(n')|\le\big(I_b(n)-I_b(n')\big)+\theta\big(Y_v(n)-Y_v(n')\big).
\]
Given $a$, the label $b$ has law $P(a,\cdot)$ and is independent of $(c,e)$, so by \eqref{eq:crit-dI} and Lemma~\ref{lem:crit-moments}, with $(b,c)$ and $(b,e)$ two steps apart, the first term has expectation at most $\delta+2c_t\delta$. For the second use \eqref{eq:crit-dY} at $v$ with the inserted pair $(c,e)$: with $d\sim P(v,\cdot)$, the pair $(d,a)$ is two steps apart and $(d,c)$, $(d,e)$ are three steps apart, so its expectation is at most $2\alpha(\delta+2c_t\delta)$. Hence $|T_1|\le A_1\delta+\beta_t\delta+2\theta\alpha\beta_t\delta$.

For $T_2$ apply (1) at the label $b$, with $H''=H_vF_a$ and $(c,e)\sim\E^*_b$. Again the terms $\varepsilon_b$ contribute at most $A_1\delta$. On $\{J_{ce}=1\}$, $|H''(n)-H''(n')|\le(Y_a(n)-Y_a(n'))+\theta(Y_v(n)-Y_v(n'))$, since $|H_v|,|F_a|\le1$ and $|F_a(n)-F_a(n')|\le|Y_a(n)-Y_a(n')|$. Both $a$ and $v$ are one step from $b$, so \eqref{eq:crit-dY}, applied at $a$ and at $v$, involves labels $d$ two steps from $b$ and pairs $(d,c)$, $(d,e)$ three steps apart, and Lemma~\ref{lem:crit-moments} bounds the expectation of each by $2\alpha(\delta+2c_t\delta)$. Hence $|T_2|\le A_1\delta+2\alpha\beta_t\delta+2\theta\alpha\beta_t\delta$. Adding the two bounds gives \eqref{eq:crit-two}.
\end{proof}

Put $u_v=F_v/w_t-1$, a function of the list. Then $u_v=e^{\zeta-Y_v}-1$ with $0\le Y_v\le\alpha$. Since $e^{1/2}<5/3$ we have $u_v\le e^\zeta-1<2/3$. Since $\zeta\mapsto\zeta(1-e^{2\zeta})$ decreases, $\zeta-\alpha=\zeta(1-e^{2\zeta})\ge\frac12(1-e)$, and $e<1+2\log3$ gives $u_v\ge e^{(1-e)/2}-1>-2/3$. Thus $|u_v|\le2/3$. For a function $u$ on $\X$ with values in $(-1,\infty)$ put
\[
 R_v(u)=\log(1+u_v)+\zeta\,\E^*_v\big[u_a+u_b+u_au_b\big].
\]
At $u=u(n)$, since $\log(1+u_v)=\zeta-Y_v$ and $\zeta(1+u_a)(1+u_b)=\zeta F_aF_b/w_t^2=\alpha F_aF_b$,
\begin{equation}\label{eq:crit-R}
 R_v(u(n))=\alpha\,\E^*_v\big[F_a(n)F_b(n)-I_a(n)I_b(n)\big].
\end{equation}

\begin{lemma}\label{lem:crit-stab}
If $\zeta\le1/2$ and $u\colon\X\to[-2/3,2/3]$, then
\[
 \int u_v\,R_v(u)\,\dd x(v)\ \ge\ c_0\,\|u\|_2^2,\qquad c_0=\tfrac34-\tfrac1{\sqrt2}.
\]
\end{lemma}

\begin{proof}
The function $s\mapsto\log(1+s)/s$ decreases on $(-1,\infty)$, and at $s=2/3$ it equals $\frac32\log\frac53>\frac34$ because $e<\frac{25}9$. Hence $s\log(1+s)\ge\frac34s^2$ for $|s|\le2/3$, and $\int u\log(1+u)\,\dd x\ge\frac34\|u\|_2^2$. Under $\PP^*$ the triple $(v,a,b)$ is exchangeable, so
\[
 \int\E^*_v\big[u_vu_a+u_vu_b+u_vu_au_b\big]\dd x(v)=\tfrac13\E^*\big[2(u_vu_a+u_au_b+u_bu_v)+3u_vu_au_b\big].
\]
We claim that $f(a,b,c)=2(ab+bc+ca)+3abc+\sqrt2(a^2+b^2+c^2)\ge0$ on $[-2/3,2/3]^3$. Then the right side is at least $-\frac{\sqrt2}3\E^*[u_v^2+u_a^2+u_b^2]=-\sqrt2\|u\|_2^2$, and $\int u_vR_v(u)\,\dd x\ge(\frac34-\sqrt2\zeta)\|u\|_2^2\ge c_0\|u\|_2^2$.

Since $2(ab+bc+ca)=(a+b+c)^2-(a^2+b^2+c^2)$, we have $f=Q+3abc$ with $Q=(a+b+c)^2+\kappa(a^2+b^2+c^2)$ and $\kappa=\sqrt2-1$. As $Q$ is even, it suffices to show $Q\ge3|abc|$ when all three numbers are nonnegative and when exactly two are nonnegative. In the first case $(a+b+c)^2\ge9(abc)^{2/3}\ge3abc$, because $abc\le1$. In the second case let $a,b\ge0$ and $c=-\gamma$ with $0<\gamma\le2/3$. For fixed $a+b$, the difference $Q-3ab\gamma$ is a decreasing function of $ab$, since $a^2+b^2=(a+b)^2-2ab$, so it is smallest at $a=b=y$, where it equals
\[
 (4+2\kappa-3\gamma)y^2-4\gamma y+(1+\kappa)\gamma^2\ \ge\ \gamma^2\Big(\sqrt2-\frac4{2\sqrt2+(2-3\gamma)}\Big)\ \ge\ \gamma^2\Big(\sqrt2-\frac4{2\sqrt2}\Big)=0,
\]
by minimizing the quadratic over $y\in\mathbb R$ (its leading coefficient is $4+2\kappa-3\gamma=2\sqrt2+(2-3\gamma)>0$, and $1+\kappa=\sqrt2$) and using $3\gamma\le2$.
\end{proof}

\begin{lemma}\label{lem:crit-quad}
With $A_3=A_2+4\alpha\beta_t$ and $A_4=\alpha A_3/(c_0w_t)$, we have $\E\|u\|_2^2\le A_4\delta$.
\end{lemma}

\begin{proof}
For each feasible list $n$, the function $v\mapsto u_v(n)$ takes values in $[-2/3,2/3]$, so Lemma~\ref{lem:crit-stab} and \eqref{eq:crit-R} give
\[
 c_0\|u(n)\|_2^2\le\int u_v(n)R_v(u(n))\,\dd x(v)=\frac\alpha{w_t}\int H_v(n)\,\E^*_v\big[F_aF_b-I_aI_b\big](n)\,\dd x(v),
\]
with $H_v=F_v-w_t$. Take expectations over $n$ and apply \eqref{eq:crit-two} with $\theta=1$.
\end{proof}

\begin{lemma}\label{lem:crit-lin}
Let $\mathsf d(c)=w_\emptyset(c;t)/w_t-1$. With $A_5=(1+2\zeta)A_1/w_t+\alpha A_2+2A_4$,
\[
 \big\|(I+2\zeta P)\mathsf d\big\|_1\le A_5\,\delta .
\]
\end{lemma}

\begin{proof}
For $|s|\le2/3$ we have $|\log(1+s)-s|\le\frac{s^2}{2(1-|s|)}\le\frac32s^2$. Since both coordinates of $\E^*_v$ have law $P(v,\cdot)$, for $u=u(n)$
\[
 R_v(u)=u_v+2\zeta(Pu)_v+r_v,\qquad |r_v|\le\tfrac32u_v^2+\zeta\,\E^*_v|u_au_b|\le\tfrac32u_v^2+\zeta\big(Pu^2\big)_v ,
\]
so $\int|r_v|\,\dd x\le(\frac32+\zeta)\|u\|_2^2\le2\|u\|_2^2$. Taking expectations over $n$, $(I+2\zeta P)\E u=\E R(u)-\E r$. Let $\sigma(v)$ be the sign of $\E R_v(u)$. By \eqref{eq:crit-R} and \eqref{eq:crit-two} with $H_v=-\sigma(v)$ and $\theta=0$, $\|\E R(u)\|_1=\int\sigma\,\E R(u)\,\dd x\le\alpha A_2\delta$, and by Lemma~\ref{lem:crit-quad}, $\|\E r\|_1\le2A_4\delta$. Finally $\E u_v=\E F_v/w_t-1$, so $\|\mathsf d-\E u\|_1\le A_1\delta/w_t$ by \eqref{eq:crit-one}, and $\|(I+2\zeta P)(\mathsf d-\E u)\|_1\le(1+2\zeta)A_1\delta/w_t$ since $P$ is a contraction on $L^1(x)$.
\end{proof}

\begin{lemma}\label{lem:crit-phiq}
Let $f\colon\X\to[-1,1]$ satisfy $\|(I+P)f\|_1\le\varepsilon$. Then for every $0<q\le1/e$,
\[
 \|f\|_1^{1+q}\le\frac{48\,\varepsilon}{q\log(1/q)} .
\]
\end{lemma}

\begin{proof}
Let $\varphi(s)=\operatorname{sgn}(s)|s|^q$ and $\psi(s,s')=(s+s')(\varphi(s)+\varphi(s'))$. Since $\varphi$ is odd and increasing, $\psi\ge0$ and $\psi(-s,-s')=\psi(s,s')$. Since every pair of a Palm triple has the Palm pair law $x(\dd v)P(v,\dd d)$, for $(v,a)$ of this law
\[
 \E^*\psi(f_v,f_a)=2\int f\varphi(f)\,\dd x+2\int\varphi(f)\,Pf\,\dd x=2\int\varphi(f)\,(I+P)f\,\dd x\le2\varepsilon,
\]
because $|\varphi(f)|\le1$. Summing over the three pairs of a Palm triple $(s_1,s_2,s_3)=(f_v,f_a,f_b)$ gives $\E^*\sum_{i<j}\psi(s_i,s_j)\le6\varepsilon$.

Let $g(y)=(1-y)(1-y^q)+y^{1+q}$ and $\gamma=\min\{1,\inf_{0\le y\le1}g(y)\}$. We claim that for all $s_1,s_2,s_3\in[-1,1]$, with $m=\max_i|s_i|$,
\begin{equation}\label{eq:crit-tri}
 \sum_{i<j}\psi(s_i,s_j)\ge\gamma\,m^{1+q}\ge\frac\gamma3\sum_i|s_i|^{1+q}.
\end{equation}
Since $\psi(-s,-s')=\psi(s,s')$ and both sides of \eqref{eq:crit-tri} are symmetric, after a simultaneous change of signs and a permutation of the coordinates we may assume $s_1\ge s_2\ge s_3$ and $s_2\ge0$. Put $M=s_1$; then $\psi(s_1,s_2)\ge M\cdot M^q$. If $s_3\ge0$, or $s_3=-m_3$ with $m_3\le M$, then $M=m$ and \eqref{eq:crit-tri} holds. If $s_3=-m_3$ with $m_3>M$, then $m=m_3$ and $\psi(s_1,s_3)=(m_3-M)(m_3^q-M^q)$, so the sum is at least $m^{1+q}g(M/m)$.

Let $L=\log(1/q)\ge1$, so $qL\le1/e$, and use $1-e^{-y}\ge y/(1+y)$. If $y\le q$, then $1-y^q\ge1-q^q\ge qL/(1+qL)$ and $1-y\ge1-1/e$, so $g(y)\ge\frac{e-1}{e+1}qL$. If $q\le y\le\sqrt q$, then $q\log(1/y)\le qL\le1/e$ and $\log(1/y)\ge L/2$, so $1-y^q\ge\frac{qL}{2(1+1/e)}$, and $1-y\ge1-e^{-1/2}$, so $g(y)\ge0.14\,qL$. If $y\ge\sqrt q$, then $g(y)\ge y^{1+q}\ge q^{(1+q)/2}\ge e^{-1/(2e)}\sqrt q$, and $\sqrt qL\le2/e$ gives $g(y)\ge\frac e2e^{-1/(2e)}qL>qL$. Hence $\gamma\ge qL/8$, as $qL\le1$.

By \eqref{eq:crit-tri}, exchangeability and Jensen's inequality,
\[
 6\varepsilon\ge\frac\gamma3\,\E^*\sum_i|s_i|^{1+q}=\gamma\,\|f\|_{1+q}^{1+q}\ge\frac{qL}8\,\|f\|_1^{1+q}.\qedhere
\]
\end{proof}

\begin{proof}[Proof of \cref{thm:critical}]
Let $r=2\zeta\in(0,1]$ and $\mathsf d$ as in Lemma~\ref{lem:crit-lin}, so that $\|(I+rP)\mathsf d\|_1\le A_5\delta$. The constants $\alpha$, $c_t$, $\beta_t$, $\zeta$ and $1/w_t$ are nondecreasing in $t$, and so are $A_1,\ldots,A_5$, which are polynomials in them with nonnegative coefficients. At $t=\sqrt e$, where $\alpha=e/2$, $c_t=\sqrt e$, $\zeta=1/2$ and $w_t=e^{-1/2}$, we get $\beta_t<5.85$, $A_1<22.6$, $A_2<67$, $A_3<98.7$, $A_4<5160$ and $A_5<1.05\cdot10^4$.

\emph{The mean.} Since $w(t)=\int w_\emptyset(c;t)\,\dd x(c)$ we have $w(t)-w_t=w_t\int\mathsf d\,\dd x$, and $\int(I+rP)\mathsf d\,\dd x=(1+r)\int\mathsf d\,\dd x$ because $P$ preserves $x$. Hence $|w(t)-w_t|\le w_tA_5\delta/(1+r)<1.05\cdot10^4\,\delta$, which proves \eqref{eq:crit-mean}. At $t=\sqrt e$ we have $w_t=e^{-1/2}$, because $\frac e2e^{-1}=\frac12$, so $w(\sqrt e)\to e^{-1/2}$ as $\Lambda_2\to0$.

\emph{Below the critical activity.} Since $\|P\mathsf d\|_1\le\|\mathsf d\|_1$, we have $\|\mathsf d\|_1\le\|(I+rP)\mathsf d\|_1+r\|\mathsf d\|_1$, so $(1-r)\|\mathsf d\|_1\le A_5\delta$. With $y=2\zeta$ we have $t^2/e=ye^{y-1}$, and $1-ye^{y-1}\le2(1-y)$ on $[0,1]$, because the difference $2y-1-ye^{y-1}$ vanishes at $y=1$ and has derivative $2-(1+y)e^{y-1}\ge0$. Hence for $t<\sqrt e$
\[
 \E_{c\sim x}\big|w_\emptyset(c;t)-w_t\big|=w_t\|\mathsf d\|_1\le\frac{A_5\,\delta}{1-2\zeta}\le\frac{2A_5\,\delta}{1-t^2/e}<\frac{2.1\cdot10^4\,\delta}{1-t^2/e}.
\]

\emph{The label-wise rate.} For $r<1$, the previous step gives $\|(I+P)\mathsf d\|_1\le\|(I+rP)\mathsf d\|_1+(1-r)\|\mathsf d\|_1\le2A_5\delta$, and for $r=1$ this is immediate. Moreover $\|\mathsf d\|_\infty\le\max\{1,e^{1/2}-1\}=1$. Put $B=1.05\cdot10^4$, so that $A_5\le B$ for every $0<t\le\sqrt e$. Apply Lemma~\ref{lem:crit-phiq} with $\varepsilon=2B\delta$ and $q=1/\ell$, which is at most $1/e$, and put $X=48\varepsilon\ell/\log\ell=96B\delta\ell/\log\ell$. Since $\ell\ge e$ we have $\ell/\log\ell\ge1$, so $X\ge\delta$. If $X\ge1$ then $\|\mathsf d\|_1\le1\le X$. Otherwise $\|\mathsf d\|_1\le X^{1/(1+q)}\le X\cdot X^{-q}$, and $X^{-q}\le\delta^{-q}\le\exp(q\log(2e^e/\delta))=e$. In both cases
\[
 \E_{c\sim x}\big|w_\emptyset(c;t)-w_t\big|\le\|\mathsf d\|_1\le96e\,B\,\frac{\delta\,\ell}{\log\ell}<2.75\cdot10^6\,\frac{\delta\,\ell}{\log\ell},
\]
which proves \eqref{eq:crit-label}. All constants are uniform in $0<t\le\sqrt e$, so $C=3\cdot10^6$ is admissible.
\end{proof}

\begin{remark}[The two rates]\label{rem:crit-exp}
The linearization of Lemma~\ref{lem:crit-lin} is the operator $I+2\zeta P$. Below the critical activity the Neumann series bounds its inverse on $L^1(x)$ by $1/(1-2\zeta)$, and this bound diverges at $t=\sqrt e$, where $2\zeta=1$. The operator itself remains uniformly coercive on $L^2(x)$: every pair of a Palm triple $(a,b,c)$ has the law $x(\dd v)P(v,\dd d)$, so $0\le\E^*[f(a)+f(b)+f(c)]^2=3\|f\|_2^2+6\langle f,Pf\rangle$, hence $P\succeq-\frac12I$ and $I+2\zeta P\succeq(1-\zeta)I\succeq\frac12I$ for $\zeta\le1/2$. The mean is unaffected, because $\int(I+P)f\,\dd x=2\int f\,\dd x$. For the label-wise deviation only the $L^1$ norm of $(I+P)\mathsf d$ is controlled, and coercivity with $\|\mathsf d\|_\infty\le1$ gives only $\|\mathsf d\|_1^2\le\|\mathsf d\|_2^2\le2\|(I+P)\mathsf d\|_1$, the rate $\Lambda_2^{1/2}$. Testing against $\operatorname{sgn}(f)|f|^q$ in place of $f$ uses the same structure: every Palm triple is a triangle of pairs, and a triangle cannot alternate in sign along all three of its pairs; inequality \eqref{eq:crit-tri} quantifies this and costs the factor $\ell/\log\ell$ in \eqref{eq:crit-label}. No step of the proof uses the path process of \cref{sec:conditional} or its contraction factor $\rho=t^2/e$.
\end{remark}

\section{Consequences and limits of the method}\label{sec:limits}

\begin{corollary}\label{cor:finite}
Let $H$ be an $r$-uniform hypergraph with $n$ vertices, $e$ edges and independence number $a\ge r-1$. Then
\[
 e\ \ge\ \frac{n^r}{r!}\Big(\frac{(r-1)!}{(1-\varepsilon_r)a^{r-1}}-1+\frac{(n)_r}{n^r}\Big),\qquad(n)_r=n(n-1)\cdots(n-r+1).
\]
\end{corollary}

\begin{proof}
Apply the proof of \cref{thm:main} to the pattern of Lemma~\ref{lem:reduction}(2) built from $H$. It has $A\le a$ and $p=(r!\,e+n^r-(n)_r)/n^r$, the second term counting tuples with a repeated label, and the proof gives $A^\ell p\ge\ell!/(1-\varepsilon_r)$ for every pattern.
\end{proof}

The correction $1-(n)_r/n^r\approx\binom r2/n$ may dominate when $a$ grows quickly with $n$. Forbidding repeated labels only inside groups improves it.

\begin{proposition}\label{prop:finite-groups}
Let $H$ be as in Corollary~\ref{cor:finite} and let $1\le k\le n$. Then
\[
 e\ \ge\ \frac{n^r}{r!}\Big(\frac{(r-1)!}{(1-\varepsilon_r)\,(a+(r-2)k)^{r-1}}-\binom r2\frac1n\Big(\frac{\lceil n/k\rceil}n\Big)^{r-2}\Big).
\]
\end{proposition}

\begin{proof}
Partition the vertices into $k$ groups of size at most $\lceil n/k\rceil$. Use the vertices as labels with the uniform law, and let $W$ equal one on the edges of $H$ and on the $r$-tuples that have a repeated label and lie in a single group. This is a pattern. In a feasible list the distinct labels form an independent set of $H$, so there are at most $a$ of them. If a group carries a repeated label, the list has at most $r-1$ positions in that group, since otherwise some $r$ positions in it including the repeated pair would be forbidden; such a group therefore contributes at most $r-2$ positions beyond its distinct labels. Hence $A\le a+(r-2)k$. A tuple with a repeated label in one group has a specified pair of equal coordinates, of probability $1/n$, and the remaining $r-2$ coordinates in the group of that label, so by the union bound
\[
 p\le\frac{r!\,e}{n^r}+\binom r2\frac1n\Big(\frac{\lceil n/k\rceil}n\Big)^{r-2}.
\]
The proof of \cref{thm:main} gives $A^\ell p\ge\ell!/(1-\varepsilon_r)$, which yields the claim.
\end{proof}

\begin{corollary}\label{cor:finite-rate}
For fixed $r\ge3$ and $r-1\le a<n$, let $H$ be as in Corollary~\ref{cor:finite}. Then
\[
 e\ \ge\ \frac{n^r}{r\,(1-\varepsilon_r)\,a^{r-1}}\Big(1-O_r\Big(\Big(\frac an\Big)^{1/(r-1)}\Big)\Big).
\]
For $r=3$ one may take $\varepsilon_3=3/40$, which gives $e\ge\frac{40}{111}\frac{n^3}{a^2}\big(1-O(\sqrt{a/n})\big)$.
\end{corollary}

\begin{proof}
Write $\Lambda_0=(r-1)!/((1-\varepsilon_r)a^{r-1})$ for the leading term and $x=(a/n)^{1/(r-1)}$, so that $a/n=x^{r-1}$.

Suppose first $ax\ge1$ and take $k=\lceil ax\rceil$, so $ax\le k\le2ax$, and $k\le n$ because $ax<a<n$. By Bernoulli's inequality the first term of Proposition~\ref{prop:finite-groups} is at least $\Lambda_0(1-(r-1)(r-2)k/a)\ge\Lambda_0(1-2(r-1)(r-2)x)$. Since $\lceil n/k\rceil\le2n/k$, the second term is at most $\binom r22^{r-2}/(nk^{r-2})$, and
\[
 \frac{a^{r-1}}{nk^{r-2}}\le\frac{a^{r-1}}{n\,a^{r-2}x^{r-2}}=\frac{a}{n\,x^{r-2}}=x .
\]
Hence the relative error is $O_r(x)$.

Suppose now $ax<1$. Corollary~\ref{cor:finite} and $1-(n)_r/n^r\le\binom r2/n$ give relative error $O_r(a^{r-1}/n)$, and
\[
 \frac{a^{r-1}}n=a^{r-2}x^{r-1}=x\,(ax)^{r-2}\le x .
\]
For $r=3$ the same argument applies with $\varepsilon_3=3/40$, since \cref{thm:sharper} gives $A^2p\ge2/(1-\varepsilon_3)$ for every pattern.
\end{proof}

The bound of Corollary~\ref{cor:finite} loses a term of order $a^{r-1}/n$ relative to the leading term and becomes vacuous when $a^{r-1}/n$ is large. Corollary~\ref{cor:finite-rate} retains the leading term whenever $a/n\to0$, and it is asymptotically stronger than Corollary~\ref{cor:finite} when $a/n^{1/r}\to\infty$ and $a/n\to0$, since then $x(ax)^{r-2}/x=(ax)^{r-2}\to\infty$.

\begin{remark}[Disjoint witnesses alone do not suffice]
In a single class with all triples forbidden, $A=2$ and $p=1$, so the total loss $1-R(\infty)$ equals $1/2$. Yet $D(t)=0$ for every $t$, since links have at most one edge, and each failure has exactly two repairs; the whole loss is the residual $z\Vres$ in \eqref{eq:flow}. The same holds for disjoint complete classes of equal mass, since each root sees only its own class. In these examples $f=\tau$ on the pairs of edges, since $k=1>\tau$, and the bounds \eqref{eq:norm} and the cover count in Lemma~\ref{lem:adjoint} lose information. In particular, adding a third disjoint witness does not increase the repair deficit once two are present.
\end{remark}

\begin{remark}[The constant for triples]\label{rem:triples}
In the dilute limit $\Lambda\to0$, the right side of Lemma~\ref{lem:assembled} with fixed admissible parameters has limit superior at most $3/28$. Indeed $\E^*B(\sigma)$, $\lambda$, all $\lambda_i$ and $\E^*Y$ tend to zero, and so do the remaining terms of $\Phi$, since $H\le3\tau\sigma$, $\delta\le Y$, $V_f\le\tau Y$ and $Y\le\sigma$. Also $M_i\le1$, $C,P_0\ge0$, and for $\rho_i\ge0$
\[
 I_i\le\int_0^\infty\frac t2e^{-7t^2/3}\,\dd t=\frac3{28}
\]
by $(1+c_it)e^{-c_it}\le1$. The estimate of \cref{sec:sharper} has the same upper bound $3/28$ in the dilute limit (see the end of \cref{sec:sharper-cert}), so the constant $40/111$ is also below the ceiling $28/75$. The value $0.4$ requires a loss $1-2/(A^2p)\ge1/6$, and Corollary~\ref{cor:dilute} shows that the dilute patterns do satisfy it. The shortfall therefore lies in the estimates of \cref{sec:triples,sec:dual}, not in the identity \eqref{eq:flow}. Extending the interpolation of \cref{sec:conditional} quantitatively to patterns with intermediate codegrees would combine with the present argument, and we leave this open.
\end{remark}

\appendix
\section{Computer verification}\label{app:verify}

The following programs are available in the directory \texttt{certificates/} of the repository
\begin{center}\repo\end{center}
and as ancillary files (directory \texttt{anc/}) of the arXiv submission; the repository README lists their expected output. Except for \texttt{palm\_036\_certificate.cpp}, which is written in C\texttt{++}17, they use only the Python standard library (version 3.10 or later) and must be run without the \texttt{-O} flag, since their checks are \texttt{assert} statements. All decisions are made in exact rational arithmetic; floating point numbers are used only for printing.

\begin{itemize}
\item \texttt{star\_cert.py} certifies \cref{sec:completion}: the integrals $\underline I_i,\overline J_i$, $\Gamma_0,\Gamma_1$, $D_0,D_1,D_a,V_0,P_0$, the inequalities $0<V_0\le\frac32D_1$, $D_a>\tau V_0$, $3c_g\tau t_\eta^2\le1$, and the interval bisection proving that \eqref{eq:score} exceeds $0.04248$. It prints $12500/35907$.
\item \texttt{scale\_test.py} checks the elementary inequalities between the constants of \cref{sec:general} for $3\le r\le100$, as a regression test; their proof for all $r$ is given in the text.
\item \texttt{coupling\_cert.py} certifies the numerical claims in the proof of \cref{thm:conditional}, for both conditions.
\item \texttt{graph\_test.py} checks \eqref{eq:pointwise} at $\tau\eta=1/12$ on all $2^{15}$ graphs on six positions, with each weight $f/\tau\in[0,1]$ at its worst value; the case $\tau\eta=0$ is immediate and intermediate values follow by linearity in $\eta$.
\item \texttt{audit.py} checks the identities of Lemma~\ref{lem:flow} on finite patterns for $r=3,\ldots,6$, the overlap multiplicities $\binom mi^2i!$ used in Lemma~\ref{lem:heavy}, the stopping rule of Lemma~\ref{lem:matching} on all ordered graphs with six vertices, and moment bounds of the kind used in \cref{sec:general}.
\item \texttt{star\_test.py} checks, on cyclically symmetric patterns with up to five labels, the identity \eqref{eq:ibp}, the bound \eqref{eq:norm} without the term $\Theta_t$, the bound \eqref{eq:corr}, and the lower bound for $\E F'$.
\item \texttt{cavity\_test.py} checks the derivative formula with pair penalties behind Lemma~\ref{lem:inter} on small patterns.
\item \texttt{palm\_036\_certificate.cpp} certifies \cref{sec:sharper-cert}: the bound $\mathcal B\ge3/40$ on all ordered codegree triples, including the unbounded tail, in integer arithmetic with outward rounding (C\texttt{++}17 with 128-bit integers; compile with \texttt{-fsanitize=undefined}, assertions enabled). It prints \texttt{PASS 2512488 leaves}.
\item \texttt{palm\_036\_checks.py} checks the local credits of \cref{sec:sharper} on all $2^{15}$ graphs on six positions, for all pair weights with $0\le12\eta f\le1$. Its second test is a dilute-limit computation that this paper does not use.
\item \texttt{palm\_local\_checks.py} certifies the constants in the proof of \cref{thm:capped}.
\end{itemize}

\subsection{Details of the certificate}\label{app:certificate}
Write $E_j(x)=\sum_{i=0}^jx^i/i!$ and $t_{\max}=5/2$. All integrals are computed exactly as integrals of polynomials with rational coefficients, separately on $[s,t_\eta]$ and $[t_\eta,t_{\max}]$. For $\underline I_i$ replace $e^{-\Upsilon_i}$ by $E_{125}(-\Upsilon_i)$ and drop the range $t>t_{\max}$. For $\overline J_i$ use $E_{126}(-\Upsilon_i)$ and add
\[
 \frac{\kappa}{2E_{60}(\Upsilon_i(t_{\max}))}\Big(\frac{t_{\max}^2}{c_i}+\frac{2t_{\max}}{c_i^2}+\frac2{c_i^3}\Big),
\]
which bounds the tail because $\Upsilon_i(t)\ge\Upsilon_i(t_{\max})+c_i(t-t_{\max})$ for $t\ge t_{\max}$. For $B$ use $E_{20}(-x)\ge e^{-x}$, which gives the lower bound
\[
 B(u)\ \ge\ \frac{1-E_{20}(-svu)}{v^2}.
\]
 For $\underline\Gamma_0,\underline\Gamma_1$ integrate $4t^jg\,E_{17}(-3t^2/2)E_{55}(-tu)$ for $j=0,1$ and take the maximum with zero; the factor $E_{17}(-3t^2/2)$ is at least $1-3t^2/2>0$ on $[s,t_\eta]$, since $3t_\eta^2/2<1$, so this is a lower bound even when the second factor is negative. Every direction follows from Taylor's theorem with remainder for the exponential.

The finite enumerations test the identities and inequalities on examples; the proofs do not depend on them.

\needspace{8\baselineskip}
\section{Formal verification in Lean}\label{app:lean}

The directory \texttt{lean/} of the repository of Appendix~\ref{app:verify} at commit \texttt{cf7a5a6}\footnote{Full hash \texttt{cf7a5a61bd7b72c56ea6887833ea8d5dfed6482b}.} contains a formalization in Lean~4 (version 4.36.0, with Mathlib pinned in \texttt{lake-manifest.json}) of \cref{sec:patterns,sec:flow,sec:general,sec:triples,sec:dual,sec:completion}, of \cref{thm:conditional}, Lemmas~\ref{lem:inter} and~\ref{lem:path} (as used) and Corollary~\ref{cor:dilute} in \cref{sec:conditional}, and of Corollary~\ref{cor:finite}. Not formalized are \cref{sec:sharper}, hence the constant $\varepsilon_3=3/40$, \cref{sec:capped,sec:critical} (\cref{thm:capped,thm:critical}, Example~\ref{ex:mean-opt} and Lemmas~\ref{lem:crit-moments}--\ref{lem:crit-phiq}), the remaining examples and remarks of \cref{sec:conditional}, the bound \eqref{eq:corr}, which is not used, Proposition~\ref{prop:finite-groups}, Corollary~\ref{cor:finite-rate}, and the passage to the limit defining $t(a+1,r)$. The build contains no \texttt{sorry} and no new axioms; \texttt{\#print axioms} reports only \texttt{propext}, \texttt{Classical.choice} and \texttt{Quot.sound} for every main statement. The labels form a finite type, which suffices by Lemma~\ref{lem:reduction}, and a list is represented by its vector of counts. The file \texttt{lean/README.md} maps every formalized statement to its Lean name.

The final statements use Mathlib notions only. For $2\le\ell\le a$ and $n\ge1$, an $(\ell+1)$-uniform family $H$ of subsets of $\{1,\dots,n\}$ in which every set of size $a+1$ contains a member satisfies the inequality of Corollary~\ref{cor:finite} with $r=\ell+1$ and $\varepsilon_r=(4r)^{-6(r-1)}/(8(r-1)!)$; for $r=3$ the same holds with $\varepsilon_3=0.04248$. Every regular triple pattern satisfies $A^2p/6\ge12500/35907$, and \cref{thm:conditional} and Corollary~\ref{cor:dilute} hold as stated, with the hypothesis on $\Lambda$. The certificate of \cref{sec:certificate} is reimplemented as a checker over the rationals, proved sound, and evaluated by the Lean kernel; it uses the Taylor degrees of Appendix~\ref{app:certificate} and the finite range $[s,5/2]$ in place of $[s,\infty)$. This is valid because the integral of $-R'(t)$ is first restricted to $[s,5/2]$, using the nonnegativity of $-R'(t)$ from Lemma~\ref{lem:flow}, and only then are the lower estimates of \cref{sec:completion} applied on this interval.

The formalization follows the proofs in the text with three changes of presentation. In the proof of Lemma~\ref{lem:heavy} the Cauchy--Schwarz step is replaced by the elementary inequality $T\le\mu\1\{T>0\}+T^2/(4\mu)$ for $T\ge0$ and $\mu>0$, and the second moment is bounded more coarsely; the final comparison has enough slack for both. In Lemma~\ref{lem:matching} the uniform marks are replaced by splitting every Poisson count into a part of mean $uzx$ and a part of mean $(1-u)zx$, and the moments of $u^\star$ arise from the derivative in $u$. In \cref{sec:conditional} the path process is encoded by averaging operators to finite depth, and Lemma~\ref{lem:path} enters through the norm bounds of its proof.

\section*{Declaration of generative AI use}
The research direction and main ideas are the author's. GPT 6.3 Astra (OpenAI) and Claude Opus 5.5 (Anthropic) assisted with mathematical exploration, drafting individual proof steps, literature searches, manuscript preparation, and the implementation of the computational certificates of Appendix~\ref{app:verify} and the Lean formalization of Appendix~\ref{app:lean}. The author checked the arguments step by step, reran the verification programs, and takes full responsibility for the paper.

\end{document}